\documentclass[11pt,a4paper]{article}
\usepackage[margin=26mm]{geometry}
\usepackage[T1]{fontenc}
\usepackage{lmodern}
\usepackage{amsmath,amssymb,amsthm,mathtools,mathrsfs}
\usepackage[colorlinks=true,linkcolor=blue,citecolor=blue,urlcolor=blue]{hyperref}
\usepackage{microtype}
\numberwithin{equation}{section}
\newtheorem{assumption}{Assumption}[section]
\newtheorem{theorem}[assumption]{Theorem}
\newtheorem{lemma}[assumption]{Lemma}

\theoremstyle{definition}
\newtheorem{definition}[assumption]{Definition}
\theoremstyle{remark}

\newcommand{\cH}{\mathcal H}
\newcommand{\A}{\mathcal A}
\newcommand{\Lop}{\mathcal L}
\newcommand{\F}{\mathcal F}
\newcommand{\Pc}{\mathcal P_{\mathrm c}}
\newcommand{\Ps}{\mathcal P_{\mathrm s}}
\newcommand{\X}{\mathbf X}
\newcommand{\XX}{\mathbb X}
\newcommand{\BB}{\mathbb B}
\newcommand{\D}{\mathcal D}
\newcommand{\dd}{\mathrm d}

\newcommand{\norm}[1]{\left\lVert #1\right\rVert}

\begin{document}
	\date{}
	\title{Amplitude equations for SPDEs driven by rough paths}
	
	\author{
		Hongjun Gao$^{1}$\thanks{E-mail: hjgao@seu.edu.cn}
		\quad
		David J. Pr\"{o}mel$^{2}$\thanks{E-mail: proemel@uni-mannheim.de}  
		\quad
		Shiduo Qu$^{1}$\thanks{Corresponding author.
			E-mail: 101300285@seu.edu.cn}
		\\[2mm]
		{\small $^{1}$School of Mathematics, Southeast University,}
		\\
		{\small Nanjing 211189, P.R. China}
		\\[1mm]
		{\small $^{2}$Institute of Mathematics, University of Mannheim,}
		\\
		{\small B6, 26, 68159 Mannheim, Germany}
	}
	\maketitle
	\begin{abstract}
		In this paper, we study a class of stochastic partial differential equations (SPDEs) near a change of stability, driven by multiplicative fractional Brownian motion with Hurst parameter $H\in(1/3,1/2)$. With the help of rough path theory, we derive the amplitude equation driven by a rough path that describes the dominant dynamics and use its solution to construct an approximation to the original SPDE. We rigorously justify this approximation by establishing error estimates in the sense of controlled rough paths. We illustrate the results with stochastic Allen-Cahn, Swift-Hohenberg, and Cahn-Hilliard equations driven by nonlinear multiplicative noise. 
	\end{abstract}
	\noindent\textbf{Keywords:}	 amplitude equations; fractional Brownian motion; multiscale analysis; stochastic partial differential equations; rough paths.
	
	\noindent {\textbf{AMS Subject Classification}} \textbf{(2020):} 35R60 $\cdot$ 60G22 $\cdot$  60L20 $\cdot$  60L50.

	\section{Introduction}
	In this paper, we consider
	\begin{equation}\label{eq1001}
		\dd u_t=\bigl[\A u_t+\varepsilon^2\Lop u_t+\F(u_t,u_t,u_t)\bigr]\dd t
		+\varepsilon^{2H}G(u_t)\dd\mathbf B^H_t,
		\qquad u(0)=u_0,
	\end{equation}
	on a real separable Hilbert space $\mathcal H$, where $0<\varepsilon\ll1$ and $\mathbf B^H$ is the geometric rough path lift of a real-valued fractional Brownian motion. We assume that $\A$ generates an analytic semigroup $S(t)$ and has a one-dimensional kernel ($\dim\ker\A=1$). The operator $\Lop$ is linear, $\F$ is symmetric and trilinear, and $G$ is a nonlinear diffusion operator satisfying $G(0)=0$. 
	
	Our aim is to describe the dominant dynamics of \eqref{eq1001} near a change of linear stability via the amplitude equations over the long time interval $[0,T\varepsilon^{-2}]$.   Let $\Pc$ and $\Ps$ denote the projections onto the kernel space $\mathcal N=\ker\A$ and its stable complement, respectively. Set $\Lop_c=\Pc\Lop$, $\F_c=\Pc\F$ and $G_c=\Pc G$. On the slow time scale, we derive the amplitude equation of $z_t\in\mathcal N$
	\begin{equation*}
		\dd z_t=\bigl[\Lop_c z_t+\F_c(z_t,z_t,z_t)\bigr]\dd t
		+DG_c(0)z_t\dd\X_t,
		\qquad z_0=\varepsilon^{-1}\Pc u_0,
	\end{equation*}
	where $\X$ is the rescaled geometric rough path with first level $X_t=\varepsilon^{2H}B^H_{\varepsilon^{-2}t}$. We then construct the approximation
	\begin{equation*}
		u_t^{\mathrm{app}}=\varepsilon z_{\varepsilon^2t}+S(t)\Ps u_0,
	\end{equation*}
	which retains the rapidly decaying stable component of the initial data. Theorem \ref{theo010} shows that the error $\mathcal{R}:=u-u^{\mathrm{app}}$ satisfies
	\begin{align*}
		\big\|(\mathcal R,\mathcal R')\big\|^{(\alpha,\tilde\alpha)}
		_{B^H,\gamma;[0,T\varepsilon^{-2}]}
		&\leq C_T\varepsilon^{1+2\alpha-12\kappa}
	\end{align*}
	with probability tending to one as $\varepsilon\to0$, where $\kappa>0$ is sufficiently small and $\tilde\alpha=\alpha-4\kappa$.

	A key feature of our result is that the approximation error is estimated in the controlled rough path topology. Let $\mathcal R$ denote the approximation error on an interval $I$. For comparison, previous studies of fractional noise used the following error norms:
	\begin{align*}
		\text{additive noise \cite{BlomkerNeamtu2022}:}\quad
		&\norm{\mathcal{R}}_{\infty,\gamma;I},\\
		\text{multiplicative noise ($H>1/2)$ \cite{QuGaoYoung}:}\quad
		&\norm{\mathcal{R}}_{\infty,\gamma;I}
		+\sup_{\substack{s<t\\s,t\in I}}
		\frac{\norm{\mathcal{R}_t-S(t-s)\mathcal{R}_s}_\gamma}{|t-s|^\rho},
		\qquad \frac12<\rho<H.
	\end{align*} 
	In the present paper, in addition to  $\mathcal R$ itself, we need to estimate its Gubinelli derivative $\mathcal R'$ and its controlled remainder $R^\mathcal R_{s,t}=\mathcal R_t-\mathcal R_s-\mathcal R'_sB^H_{s,t}$.
	More precisely, the error norm consists of five terms:
	\begin{align*}
		\big\|(\mathcal R,\mathcal R')\big\|^{(\alpha,\tilde\alpha)}_{B^H,\gamma;I}
		={}&\|\mathcal R\|_{\infty,\gamma;I}
		+\|\mathcal R'\|_{\infty,\gamma-\alpha;I}
		+\|\mathcal R'\|_{\tilde\alpha,\gamma-2\alpha;I}\\
		&+\|R^{\mathcal R}\|_{\tilde\alpha,\gamma-\alpha;I}
		+\|R^{\mathcal R}\|_{2\tilde\alpha,\gamma-2\alpha;I}.
	\end{align*}
	Thus, controlling all five quantities requires estimates beyond those used for additive fractional noise or in the Young case.
	
	To put our result in context, we briefly review the development of amplitude equations for SPDEs. Near a change of linear stability, the critical modes evolve slowly, while the stable modes decay rapidly. 
	This separation of time scales motivates the approximation of the dominant dynamics by lower-dimensional amplitude equations.   
	In 2001, Bl\"omker et al. \cite{BlomkerMaierPaapeSchneider2001} established the first rigorous result about amplitude equations for the stochastic Swift-Hohenberg equation. 
	Subsequent results treated general SPDEs with cubic nonlinearities \cite{BlomkerMohammed2013}, quadratic nonlinearities \cite{BlomkerHairerPavliotis2007}, and large or unbounded domains \cite{BlomkerHairerPavliotis2005,BianchiBlomkerSchneider2019,Bi1,Mo6}.
	For multiplicative noise, Bl\"omker and Fu \cite{BlomkerFu2020} considered nonlinear diffusion coefficients, extending the linear multiplicative setting of  \cite{Blomker2007}. 
	Further developments include combinations of additive and multiplicative noise \cite{QuLiShi2022}, quadratic nonlinearities \cite{QuLiShi2026}, higher-order approximations \cite{QuGao2024}, and L$\acute{\textup{e}}$vy noise \cite{YuanBlomker2022}. Amplitude equations have also been applied to invariant measures \cite{BlomkerHairer2004}, random invariant manifolds \cite{BlomkerWang2010}, random attractors \cite{Bl13}, finite-time Lyapunov exponents \cite{BlomkerNeamtu2023} and stochastic Hopf bifurcations  \cite{MengNamachchivayaPerkowski2023}.

	For fractional Brownian noise,  Bl\"omker \cite{Blomker2005} considered additive fractional noise with $H>1/2$, with applications to the onset of convection. Bl\"omker and Neam\c{t}u \cite{BlomkerNeamtu2022} subsequently treated additive fractional noise with $H\in(0,1)$. Related results on finite-time Lyapunov exponents were obtained in \cite{NeamtuBlomker2025}.   In \cite{BlomkerNeamtu2022}, Bl\"omker and Neam\c{t}u pointed out that ``it would be desirable to extend these results to SPDEs perturbed by rough nonlinear multiplicative noise''.    
	As a step toward this problem, we  considered linear multiplicative fractional noise with $H>1/2$ in our earlier work \cite{QuGaoYoung}, where we obtained first- and second-order approximations via amplitude equations using the mild sewing lemma.  	However, the existing results discussed above do not cover nonlinear multiplicative fractional noise with $1/3<H<1/2$. Therefore, we address this problem by studying the SPDE in \eqref{eq1001}. The main novelty and contribution of the present work lie in rigorously establishing a quantitative approximation over the long time scale  for SPDEs driven by nonlinear multiplicative fractional Brownian noise with $1/3<H<1/2$, as shown in Theorem \ref{theo010}.

	A key technique of our work is a refined sewing lemma for rough convolutions in the stable space. 
	On the slow time scale, the stable semigroup contains the fast factor $S(\varepsilon^{-2}t)$. A direct application of the sewing lemma  in \cite{MR4299812} does not make explicit the powers of $\varepsilon$ needed for our multiscale argument. Lemma \ref{rri}   
	retains this fast-scale dependence and allows us to adjust the temporal and spatial regularity simultaneously. This flexibility enables us to estimate the stable rough convolution in each of the norms as required.

	The stable initial component  presents another difficulty. Although  it decays exponentially on the slow time scale, it is not necessarily small near the initial time. Moreover, its H\"older seminorms can grow as $\varepsilon\to0$, which also enter the estimates for the Gubinelli derivative and the controlled remainder. We therefore estimate the initial component together with its associated rough convolution separately from the remaining terms. Retaining the exponential decay in the corresponding estimates  allows us to bound the rough integrals involving the initial data as desired.

	For the center component, the nonlinear diffusion may introduce coupling between the center and stable modes, unlike the linear multiplicative setting of \cite{QuGaoYoung}. To  derive the amplitude equations, we need to show that the additional rough integrals arising from this coupling are of higher order in the controlled rough path norm.
	Moreover, the error arguments in \cite{BlomkerFu2020} do not apply directly to our settings.     Since the critical space and the noise are one-dimensional, the  amplitude equation is scalar. 
	We therefore employ an exponential transformation as in \cite{CaoGao2024}, which transforms
	the amplitude equation to an ODE with random coefficients  and allows us to establish its global existence. Together with the estimates for the higher-order terms, this transformation also enables us to derive the desired error bounds.

	In terms of convergence exponents, our estimate is consistent with the  previous work  as follows
	\begin{align*}
		\text{Standard Brownian motion \cite{BlomkerFu2020}:}~~
		&\varepsilon^{2-},\\
		\text{Fractional Brownian motion with $H\in(\frac{1}{2},1)$ \cite{QuGaoYoung}:}~~
		&\varepsilon^{1+2\beta-},
		~~\frac12<\beta<H,\\
		\text{Fractional Brownian motion with $H\in(\frac{1}{3},\frac{1}{2})$ :}~~
		&\varepsilon^{1+2\alpha-},
		~~\frac13<\alpha<H<\frac12.
	\end{align*}
	Indeed, the convergence rate depends primarily on the Hurst index $H$ and can be arbitrarily close to $1+2H$, which tends to $2$ as $H\to1/2$.

	The one-dimensional assumptions are particularly useful for the scalar exponential transformation and the  global existence of the amplitude equations. For higher-dimensional critical spaces, this scalar argument no longer applies directly, while multidimensional noise may involve noncommuting diffusion operators, creating further difficulties for the error analysis. Extending the present results in these directions is a natural topic for future work. Another extension concerns SPDEs with quadratic nonlinearities, for which interactions between critical and stable modes may make the derivation of the amplitude equation differ  from that in the cubic case, as in the standard Brownian setting~\cite{BlomkerHairerPavliotis2007,QuLiShi2026}.   Such an extension would allow us to study stochastic Burgers equations driven by fractional Brownian motion.

	The paper is organized as follows. Section 2 introduces the assumptions and rough path preliminaries. Section 3 derives the amplitude equation and proves the approximation theorem. Section 4 verifies the abstract assumptions for three concrete equations with nonlinear multiplicative fractional noise.

	\section{Preliminaries}
	
	\subsection{Assumptions and notations}
	
	Let $\cH$ be a real separable Hilbert space. Throughout this paper, fix
	\begin{equation*}
		T>0,\qquad \frac13<\alpha<H<\frac12,\qquad
		\gamma \in\mathbb R,\qquad 2\alpha\leq\mu<1,\qquad 0\leq\sigma<\alpha.
	\end{equation*} $C$ denotes a positive constant that may change
	from line to line and depends only on the fixed parameters, but is independent of $\varepsilon$. When dependence on a particular parameter is relevant, we indicate it by a subscript, for example, $C_T$.
	
	For Banach spaces $E$ and $F$, let $\mathcal L(E;F)$ denote the space of bounded linear operators from $E$ to $F$, and let $\mathcal L^j(E;F)$ denote the space of bounded $j$-linear maps from $E^{\times j}$ to $F$, equipped with its operator norm. We write $\mathcal L(E)=\mathcal L(E;E)$.
	
	\begin{assumption}\label{assu1}
		The operator $\A$ is non-positive and self-adjoint on $\cH$, with a complete orthonormal eigenbasis $(e_k)_{k\geq1}$ satisfying
		$$
		\A e_k=-\lambda_k e_k,\qquad
		0=\lambda_1<\lambda_2\leq\lambda_3\leq\cdots,
		\qquad \lambda_k\longrightarrow\infty.
		$$
		Assume also that $\lambda_k\geq c k^m$ for all sufficiently large $k$, for some constants $c,m>0$. Let $\mathcal N=\ker\A$ and $\mathcal S=\mathcal N^\perp$, so that $\dim\mathcal N=1$.
	\end{assumption}
	
	Let $\Pc$ be the spectral projection onto $\mathcal N$ and let $\Ps=I-\Pc$. For a map $L$, write $L_c=\Pc L$ and $L_s=\Ps L$.
	
	\begin{definition}\label{def1}
		For $r\in\mathbb R$, let $\cH^r$ be the completion of the finite linear combinations of $(e_k)_{k\geq1}$ in the norm
		\begin{equation}\label{eq:scale}
			\norm{v}_r^2=\sum_{k\geq1}(1+\lambda_k)^{2r}|v_k|^2.
		\end{equation}
		For $r\geq0$, this space is $D((I-\A)^r)$; for $r<0$, it is the completion of $\cH$ in the norm \eqref{eq:scale}.
	\end{definition}
	
	If $r_1\geq r_0$, then $\cH^{r_1}\hookrightarrow\cH^{r_0}$ and $\norm{v}_{r_0}\leq\norm{v}_{r_1}$. Moreover,
	\begin{equation*}
		\norm{v}_{(1-\zeta)r_0+\zeta r_1}
		\leq\norm{v}_{r_0}^{1-\zeta}\norm{v}_{r_1}^{\zeta},
		\qquad 0\leq\zeta\leq1.
	\end{equation*}
	
	The operator $\A$ generates the analytic semigroup
	$
	S(t)v=e^{t\A}v=\sum_{k\geq1}e^{-\lambda_k t}v_ke_k.
	$
	For $r\in\mathbb R$, $\eta\geq0$, $0\leq\nu\leq1$, and $0<t\leq T$,
	\begin{align}
		\norm{S(t)}_{\mathcal L(\cH^r)}&\leq1,\label{eqq002}\\
		\norm{S(t)}_{\mathcal L(\cH^r,\cH^{r+\eta})}
		&\leq C_{\eta,T}t^{-\eta},\notag\\
		\norm{S(t)-I}_{\mathcal L(\cH^r,\cH^{r-\nu})}
		&\leq t^\nu.\label{eqq001}
	\end{align}
	
	For a fixed $0<\lambda<\lambda_2$, the stable part satisfies
	\begin{equation}\label{eqq003}
		\norm{S(t)\Ps}_{\mathcal L(\cH^r,\cH^{r+\eta})}
		\leq C_{\eta,\lambda}t^{-\eta}e^{-\lambda t},\qquad t>0,
	\end{equation}
	For the center component, we have $S(t)\Pc=\Pc$.
	
	\begin{assumption}\label{assu2}
		The operator $\Lop:\cH^\gamma\to\cH^{\gamma-\mu}$ is bounded and linear, and commutes with $\Pc$ and $\Ps$.
	\end{assumption}
	
	\begin{assumption}\label{assu3}
		The map $\F:(\cH^\gamma)^3\to\cH^{\gamma-\mu}$ is symmetric and trilinear and satisfies
		\begin{equation*}
			\norm{\F(u,v,w)}_{{\gamma-\mu}}
			\leq C_\gamma\norm{u}_{\gamma}\norm{v}_{\gamma}\norm{w}_{\gamma},
			\qquad u,v,w\in\cH^{\gamma}.
		\end{equation*}
		Furthermore,
		$
		\langle\F_{c}(e_1,e_1,e_1),e_1\rangle_{\cH}\leq0.
		$
	\end{assumption}
	
	Write $\F(u)=\F(u,u,u)$ for the corresponding cubic map $\cH^{\gamma}\to\cH^{\gamma-\mu}$.
	
	\begin{assumption}\label{assu4}
		On a complete probability space $(\Omega,\mathscr F,\mathbb P)$, let $B^H$ be a real fractional Brownian motion with Hurst parameter $H\in(1/3,1/2)$ and covariance
		$$
		\mathbb E[B^H_tB^H_s]
		=\tfrac12\bigl(t^{2H}+s^{2H}-|t-s|^{2H}\bigr).
		$$
	\end{assumption}
	
	\begin{assumption}\label{assu5}
		For $\theta\in\{0,\alpha,2\alpha\}$, the map
		$
		G:\cH^{\gamma-\theta}\longrightarrow\cH^{\gamma-\theta-\sigma}
		$
		is three times continuously Fr\'echet differentiable with $G(0)=0$, and
		\begin{equation*}
			\sup_{u\in\cH^{\gamma-\theta}}
			\norm{D^jG(u)}_{\mathcal L^j(\cH^{\gamma-\theta};\cH^{\gamma-\theta-\sigma})}<\infty,
			\qquad j=1,2,3.
		\end{equation*}
		The derivative of $DG(\cdot)G(\cdot):\mathcal{H}^{\gamma-\alpha}\rightarrow
		\mathcal{H}^{\gamma-2\alpha-\sigma} $ is bounded. Moreover, $DG(0)$ commutes with $\mathcal{P}_{c}$ and $\mathcal{P}_{s}$.
	\end{assumption}
	
	Assumption \ref{assu5} implies
	\begin{align}
		\norm{G(u)}_{\gamma-\theta-\sigma}&\leq C\norm{u}_{\gamma-\theta},\label{eq:G-growth}\\
		\norm{G(u)-G(v)}_{\gamma-\theta-\sigma}&\leq C\norm{u-v}_{\gamma-\theta}, \notag\\
		\norm{D^jG(u)[v_1,\ldots,v_j]}_{\gamma-\theta-\sigma}
		&\leq C\prod_{\ell=1}^j\norm{v_\ell}_{\gamma-\theta},
		\qquad j=1,2,3.\label{eq:G-evaluated}
	\end{align}
	
	\subsection{Rough paths and rough integration}
	\label{subsec:rough}
	Referring to \cite{MR4299812}, we review some concepts of rough paths.
	Let $I=[a,b]\subseteq[0,T]$, with $a<b$, and let $E$ be a Banach space. We write $C(I;E)$ for the space of continuous maps $z:I\to E$, equipped with the norm
	\begin{equation*}
		\norm{z}_{\infty,E;I}:=\sup_{t\in I}\norm{z_t}_E.
	\end{equation*}
	For such a path, let $\delta z_{s,t}:=z_t-z_s$. Define the H\"older seminorm and the corresponding norm by
	\begin{align}
		\norm{z}_{\alpha,E;I}
		&:=\sup_{a\leq s<t\leq b}
		\frac{\norm{\delta z_{s,t}}_E}{|t-s|^\alpha},
		\notag\\
		\norm{z}_{\alpha,\infty,E;I}
		&:=\norm{z}_{\infty,E;I}+\norm{z}_{\alpha,E;I}.
		\label{eq:holder-norm}
	\end{align}
	Then
	\begin{equation*}
		C^\alpha(I;E)
		:=\{z\in C(I;E):\norm{z}_{\alpha,E;I}<\infty\},
	\end{equation*}
	with norm \eqref{eq:holder-norm}.
	
	Set
	$$
	\Delta_I^2=\{(s,t):a\leq s\leq t\leq b\},\qquad
	\Delta_I^3=\{(s,u,t):a\leq s\leq u\leq t\leq b\}.
	$$
	For $j=1,2$, let $C_2^{j\alpha}(I;E)$ consist of the continuous functions $f:\Delta_I^2\to E$  with finite norm
	\begin{equation*}
		\norm{f}_{j\alpha,E;I}
		:=\sup_{a\leq s<t\leq b}
		\frac{\norm{f_{s,t}}_E}{|t-s|^{j\alpha}}.
	\end{equation*}
	For a two-parameter function $\Xi$, set
	$
	(\delta\Xi)_{s,u,t}:=\Xi_{s,t}-\Xi_{s,u}-\Xi_{u,t}.
	$
	
	When $E=\cH^r$, we replace $E$ in the norm subscripts by $r$; for example, $\norm{z}_{\alpha,r;I}=\norm{z}_{\alpha,\cH^r;I}$. When $E=\mathbb R$, omit the space subscript. The interval subscript is also omitted when the interval is fixed. 
	
	\begin{definition}[Rough paths]\label{def:rough-path}
		An $\alpha$-H\"older rough path on $I$ is a pair $\X=(X,\XX)$ such that $ X\in C^\alpha(I;\mathbb R),
		\XX\in C_2^{2\alpha}(I;\mathbb R),
		$ and Chen's relation holds: $
		\XX_{s,t}=\XX_{s,u}+\XX_{u,t}+X_{s,u}X_{u,t},~(s,u,t)\in\Delta_I^3,
		$ where $X_{s,t}=X_t-X_s$. We set $
		\rho_\alpha(\X;I)=\norm{X}_{\alpha;I}+\norm{\XX}_{2\alpha;I}.
		$
	\end{definition}
	
	For a scalar geometric rough path the second level is $
	\XX_{s,t}=\tfrac12 X_{s,t}^2.
	$ Since $\alpha<H$, almost every sample path of $B^H$ lies in $C^\alpha([0,T];\mathbb R)$. Its canonical geometric lift is
	\begin{equation*}
		\mathbf B^H=(B^H,\BB^H),\qquad
		\BB^H_{s,t}=\tfrac12(B^H_t-B^H_s)^2.
	\end{equation*}
	
	\begin{definition}[Controlled rough paths]\label{def:controlled}
		Fix a rough path $\X$ and $r\in\mathbb R$. We call	a pair $(y,y')$ a controlled rough path  if $ y\in C(I;\cH^r), y'\in C(I;\cH^{r-\alpha})
		\cap C^\alpha(I;\cH^{r-2\alpha}),
		$ and the remainder $ R^y_{s,t}:=y_t-y_s-y'_sX_{s,t} $ belongs to $ C_2^\alpha(I;\cH^{r-\alpha})
		\cap C_2^{2\alpha}(I;\cH^{r-2\alpha}).
		$ The path $y'$ is called a Gubinelli derivative of $y$. The space of controlled rough paths is denoted by  $\D^{2\alpha}_{X,r}(I)$. We equip this space with the norm
		\begin{align*}
			\norm{(y,y')}_{X,2\alpha,r;I}
			:={}\norm{y}_{\infty,r;I}
			+\norm{y'}_{\infty,r-\alpha;I}
			+\norm{y'}_{\alpha,r-2\alpha;I}+\norm{R^y}_{\alpha,r-\alpha;I}
			+\norm{R^y}_{2\alpha,r-2\alpha;I}.
		\end{align*}
	\end{definition}
	
	We note that $\D^{2\alpha}_{X,r}(I)$ is a Banach space. For $0\leq\zeta\leq1$, interpolation gives
	\begin{equation*}
		\norm{R^y_{s,t}}_{r-(1+\zeta)\alpha}
		\leq\norm{R^y}_{\alpha,r-\alpha;I}^{1-\zeta}
		\norm{R^y}_{2\alpha,r-2\alpha;I}^{\zeta}
		|t-s|^{(1+\zeta)\alpha}.
	\end{equation*}
	Both projections preserve controlled pairs and act on their remainders by $R^{\Pc y}=\Pc R^y$ and $R^{\Ps y}=\Ps R^y$. Also, $(S(\cdot-a)v,0)\in\D^{2\alpha}_{X,r}(I)$ for every $v\in\cH^r$.

	\begin{lemma}[Rough integration]\label{ri} \cite{MR4299812}
		Let $\X$ be an $\alpha$-H\"older rough path on $[0,T]$ and $(y,y')\in\D^{2\alpha}_{X,\gamma}(I)$. Then, for $s<t$ in $I$, the rough convolution is defined by
		\begin{equation*}
			\int_s^tS(t-r)y_r\dd\X_r
			=\lim_{|\pi|\to0}\sum_{[u,v]\in\pi}
			S(t-u)\bigl(y_uX_{u,v}+y'_u\XX_{u,v}\bigr)
		\end{equation*}
		exists in $\mathcal{H}^{\gamma-2\alpha}$, where the limit over partitions $\pi$ of $[s, t]$ is independent of the concrete choice of these partitions. For every $0\leq\eta<3\alpha$,  it holds
		\begin{align*}
			&\norm{\int_s^tS(t-r)y_r\dd\X_r-S(t-s)(y_sX_{s,t}+y'_s\XX_{s,t})}_{\gamma-2\alpha+\eta}\\
			\leq& C_{\alpha,\gamma,\eta,T,\X}\norm{(y,y')}_{X,2\alpha,\gamma;I}|t-s|^{3\alpha-\eta}.
		\end{align*}
	\end{lemma}
	
	\begin{lemma}\cite{HesseNeamtu2022}\label{lhn}
		Under the assumptions of Lemma~\ref{ri}, let
		$
		(z,z')=(\int^{\cdot}_{a}S(\cdot-r)y_{r}\dd\X_r,y).
		$
		Then, 	$(z,z')\in\D^{2\alpha}_{X,\gamma+\sigma}(I)$ and
		$
		\|z,z'\|_{X,2\alpha,\gamma+\sigma;I}\leq C_{\alpha,\gamma,T,\X} \norm{(y,y')}_{X,2\alpha,\gamma;I}.
		$
	\end{lemma}
	\begin{lemma}[Rough integration in the stable space]\label{rri} Under the assumptions of Lemma~\ref{ri}, suppose that
		$\Pc y_r=\Pc y'_r=0$ for every $r\in I$. Let $
		\frac13<\tilde\alpha\leq \alpha.
		$ For $k>0$ and $s<t$ in $I$, set
		\begin{equation*}
			\mathscr R_{s,t}
			:=\int_s^t S(k(t-r))y_r\dd\X_r
			-S(k(t-s))
			\bigl(y_sX_{s,t}+y'_s\XX_{s,t}\bigr).
		\end{equation*}
		Let $ 0\leq\eta<2\tilde\alpha+\alpha $ and let $\delta\geq0$ satisfy $
		\eta-1<\delta<2\tilde\alpha+\alpha-1.
		$ Then
		\begin{align}
			&\norm{\mathscr R_{s,t}}_{\gamma-2\alpha+\eta}\notag\\
			\leq{}&
			C_{\alpha,\tilde\alpha,\delta,\eta,\lambda}
			k^{-\eta}
			\bigl((t-s)\wedge k^{-1}\bigr)^{1-\eta+\delta}
			\times
			\Bigl[
			\norm{X}_{\alpha;I}
			\norm{R^y}_{2\tilde\alpha,\gamma-2\alpha;I}
			(t-s)^{2\tilde\alpha+\alpha-1-\delta}
			\notag\\
			&+
			\norm{\XX}_{2\alpha;I}
			\norm{y'}_{\tilde\alpha,\gamma-2\alpha;I}
			(t-s)^{\tilde\alpha+2\alpha-1-\delta}
			+
			k^{2\alpha}
			\norm{X}_{\alpha;I}
			\norm{y}_{\infty,\gamma;I}
			(t-s)^{3\alpha-1-\delta}
			\notag\\
			&+
			k^\alpha
			\norm{\XX}_{2\alpha;I}
			\norm{y'}_{\infty,\gamma-\alpha;I}
			(t-s)^{3\alpha-1-\delta}
			\Bigr].
			\label{eq009}
		\end{align}
	\end{lemma}
	
	\begin{proof}
		For $s\leq u<w<v\leq t$, define
		\[
		\xi_{u,v}:=y_uX_{u,v}+y'_u\XX_{u,v}
		\]
		and
		\begin{align*}
			\Lambda_{u,w,v}:={}&
			-S(k(w-u))R^y_{u,w}X_{w,v}
			-S(k(w-u))(\delta y'_{u,w})\XX_{w,v}
			\\
			&+(S(k(w-u))-I)y_wX_{w,v}
			+(S(k(w-u))-I)y'_w\XX_{w,v}.
		\end{align*}
		By \eqref{eqq002} and \eqref{eqq001}, we have
		\begin{align*}
			\norm{\Lambda_{u,w,v}}_{\gamma-2\alpha}
			\leq{}&
			C
			\norm{X}_{\alpha;I}
			\norm{R^y}_{2\tilde\alpha,\gamma-2\alpha;I}
			(w-u)^{2\tilde\alpha}(v-w)^\alpha
			\notag\\
			&+
			C
			\norm{\XX}_{2\alpha;I}
			\norm{y'}_{\tilde\alpha,\gamma-2\alpha;I}
			(w-u)^{\tilde\alpha}(v-w)^{2\alpha}
			\\
			&+
			C
			k^{2\alpha}
			\norm{X}_{\alpha;I}
			\norm{y}_{\infty,\gamma;I}
			(w-u)^{2\alpha}(v-w)^\alpha
			\\\
			&+
			C
			k^\alpha
			\norm{\XX}_{2\alpha;I}
			\norm{y'}_{\infty,\gamma-\alpha;I}
			(w-u)^\alpha(v-w)^{2\alpha}.
		\end{align*}
		
		Let $\pi_n$ be the uniform dyadic partition of $[s,t]$ with mesh $\ell_n=2^{-n}(t-s)$, and define
		\[
		I^n_{s,t}
		:=\sum_{[u,v]\in\pi_n}S(k(t-u))\xi_{u,v}.
		\]
		For each $[u,v]\in\pi_n$, let $w=(u+v)/2$. The preceding identity implies
		\begin{equation*}
			I^{n+1}_{s,t}-I^n_{s,t}
			=-\sum_{[u,v]\in\pi_n}
			S(k(t-w))\Lambda_{u,w,v}.
		\end{equation*}
		By \eqref{eqq003},
		\[
		\norm{S(k(t-w))\Ps}
		_{\mathcal L(\cH^{\gamma-2\alpha},
			\cH^{\gamma-2\alpha+\eta})}
		\leq
		C_{\eta,\lambda}
		k^{-\eta}(t-w)^{-\eta}
		e^{-\lambda k(t-w)}.
		\]
		Therefore,
		\begin{align*}
			\norm{I^{n+1}_{s,t}-I^n_{s,t}}
			_{\gamma-2\alpha+\eta}
			&\leq
			C_{\eta,\lambda}
			k^{-\eta}
			\Bigl[
			\norm{X}_{\alpha;I}
			\norm{R^y}_{2\tilde\alpha,\gamma-2\alpha;I}
			\ell_n^{2\tilde\alpha+\alpha}
			+
			\norm{\XX}_{2\alpha;I}
			\norm{y'}_{\tilde\alpha,\gamma-2\alpha;I}
			\ell_n^{\tilde\alpha+2\alpha}
			\\
			&~~~+
			k^{2\alpha}
			\norm{X}_{\alpha;I}
			\norm{y}_{\infty,\gamma;I}
			\ell_n^{3\alpha}
			+
			k^\alpha
			\norm{\XX}_{2\alpha;I}
			\norm{y'}_{\infty,\gamma-\alpha;I}
			\ell_n^{3\alpha}
			\Bigr]
			\\
			&~~~\times
			\sum_{[u,v]\in\pi_n}
			(t-w)^{-\eta}e^{-\lambda k(t-w)}.
		\end{align*}
		
		Since $t-w\geq\ell_n/2$ and $\delta\geq0$, we have $ (t-w)^{-\eta}
		\leq
		2^\delta\ell_n^{-\delta} (t-w)^{-\eta+\delta}. $ For every $r\in[w,w+\ell_n/4]$, we have
		$
		\frac12(t-w)\leq t-r\leq t-w.
		$
		Thus,
		$
		(t-w)^{-\eta+\delta}
		e^{-\lambda k(t-w)}
		\leq
		2^{(\delta-\eta)_+}
		(t-r)^{-\eta+\delta}
		e^{-\lambda k(t-r)}.
		$
		Integrating both sides with respect to $r$ yields
		\begin{align*}
			\frac{\ell_n}{4}
			(t-w)^{-\eta+\delta}
			e^{-\lambda k(t-w)}
			\leq
			2^{(\delta-\eta)_+}
			\int_w^{w+\ell_n/4}
			(t-r)^{-\eta+\delta}
			e^{-\lambda k(t-r)}\,\dd r.
		\end{align*}
		We further derive
		\begin{align*}
			\sum_{[u,v]\in\pi_n}
			(t-w)^{-\eta}e^{-\lambda k(t-w)}
			\leq&
			C_{\eta,\delta}\ell_n^{-1-\delta}
			\sum_{[u,v]\in\pi_n}
			\int_w^{w+\ell_n/4}
			(t-r)^{-\eta+\delta}
			e^{-\lambda k(t-r)}\,\dd r\\
			\leq&
			C_{\eta,\delta}\ell_n^{-1-\delta}
			\int_s^t
			(t-r)^{-\eta+\delta}
			e^{-\lambda k(t-r)}\,\dd r\\
			\leq&
			C_{\eta,\lambda,\delta}
			\ell_n^{-1-\delta}
			\bigl((t-s)\wedge k^{-1}\bigr)^{1-\eta+\delta},
		\end{align*}
		where the last inequality follows from $\delta>\eta-1$. It follows that
		\begin{align}
			\norm{I^{n+1}_{s,t}-I^n_{s,t}}
			_{\gamma-2\alpha+\eta}
			&\leq
			C_{\eta,\delta,\lambda}
			k^{-\eta}
			\bigl((t-s)\wedge k^{-1}\bigr)^{1-\eta+\delta}
			\times
			\Bigl[
			\norm{X}_{\alpha;I}
			\norm{R^y}_{2\tilde\alpha,\gamma-2\alpha;I}
			\ell_n^{2\tilde\alpha+\alpha-1-\delta}
			\notag\\
			&~~~+
			\norm{\XX}_{2\alpha;I}
			\norm{y'}_{\tilde\alpha,\gamma-2\alpha;I}
			\ell_n^{\tilde\alpha+2\alpha-1-\delta}
			+
			k^{2\alpha}
			\norm{X}_{\alpha;I}
			\norm{y}_{\infty,\gamma;I}
			\ell_n^{3\alpha-1-\delta}
			\notag\\
			&~~~+
			k^\alpha
			\norm{\XX}_{2\alpha;I}
			\norm{y'}_{\infty,\gamma-\alpha;I}
			\ell_n^{3\alpha-1-\delta}
			\Bigr].
			\label{eq015}
		\end{align}
		
		Since $\delta<2\tilde\alpha+\alpha-1$ and $\tilde\alpha\leq\alpha$, all three powers of $\ell_n$ in \eqref{eq015} are positive. Hence the series of dyadic differences converges in $\cH^{\gamma-2\alpha+\eta}$. For each fixed $k>0$, Lemma~\ref{ri}, applied to the semigroup $t\mapsto S(kt)$, identifies the limit in $\cH^{\gamma-2\alpha}$ with the rough convolution, independently of the partitions. Hence the limits in the two spaces coincide.
		
		Finally, $ I^0_{s,t} = S(k(t-s))
		\bigl(y_sX_{s,t}+y'_s\XX_{s,t}\bigr).
		$ Summing \eqref{eq015} over $n$ proves \eqref{eq009}.
	\end{proof}
	
	For $(y,y')\in\D^{2\alpha}_{X,\gamma}(I)$, define
	\begin{align*}
		\big\|(y,y')\big\|^{(\alpha,\tilde\alpha)}_{X,\gamma;I}
		:={}&\norm{y}_{\infty,\gamma;I}
		+\norm{y'}_{\infty,\gamma-\alpha;I}
		+\norm{y'}_{\tilde\alpha,\gamma-2\alpha;I}
		\notag\\
		&+\norm{R^y}_{\tilde\alpha,\gamma-\alpha;I}
		+\norm{R^y}_{2\tilde\alpha,\gamma-2\alpha;I}.
	\end{align*}
	
	\begin{lemma}
		\label{ccrp}
		Under the assumptions of Lemma~\ref{ri} with $I=[0,T]$,  let $\frac13<\tilde\alpha<\alpha\leq\frac12$. Define, for $t\in[0,T]$,
		$
		f(t):=\|(y,y')\big\|^{(\alpha,\tilde\alpha)}_{X,\gamma;[0,t]}.
		$
		Then $f$ is finite, nondecreasing, and continuous on $[0,T]$, with $ f(0)=\norm{y_0}_\gamma+\norm{y'_0}_{\gamma-\alpha}. $
	\end{lemma}
	
	\begin{proof}
		For $h>0$, we have
		\begin{align*}
			\norm{y'}_{\tilde\alpha,\gamma-2\alpha;[0,t+h]}-\norm{y'}_{\tilde\alpha,\gamma-2\alpha;[0,t]}
			\leq \norm{y'}_{\tilde\alpha,\gamma-2\alpha;[t,t+h]}
			\leq Ch^{\alpha-\tilde\alpha}.
		\end{align*}
		For $i=1,2$, it also holds
		\begin{align*}
			&\norm{R^y}_{i\tilde\alpha,\gamma-i\alpha;[0,t+h]}-\norm{R^y}_{i\tilde\alpha,\gamma-i\alpha;[0,t]}\\
			\leq{}&\norm{R^y}_{i\tilde\alpha,\gamma-i\alpha;[t,t+h]}
			+\sup_{0\leq u<t<v\leq t+h}
			\frac{\norm{(y'_t-y'_u)X_{t,v}}_{\gamma-i\alpha}}{(v-u)^{i\tilde\alpha}}\\
			\leq{}&Ch^{i(\alpha-\tilde\alpha)}.
		\end{align*}
		These estimates prove right continuity of $f(t)$. Similarly, we can show the left continuity holds.
	\end{proof}
	
	\subsection{Local existence of mild solutions}
	
	We establish local existence and uniqueness for \eqref{eq1001} by truncating the cubic drift. For the existence argument, it suffices to consider $\varepsilon=1$. For $R>0$, choose $\chi_R\in C^1(\mathbb R;[0,1])$ with bounded derivative such that
	\[
	\chi_R(x)=
	\begin{cases}
		1,& |x|\leq R,\\
		0,& |x|\geq R+1.
	\end{cases}
	\]
	Define
	$
	\F_R(u):=\chi_R(\norm{u}_\gamma)\F(u),
	N_R(u):=\Lop u+\F_R(u).
	$
	Then the map $\F_R:\cH^\gamma\to\cH^{\gamma-\mu}$ is globally Lipschitz. To see this, suppose without loss of generality that $\|u_{1}\|_{\gamma}\leq\|u_{2}\|_{\gamma} $ and $|\chi_{R}'(x)|\leq C_{R}$. We have
	\begin{align*}
		&\|\chi_{R}(\|u_{1}\|_{\gamma})\mathcal{F}(u_{1})- \chi_{R}(\|u_{2}\|_{\gamma})\mathcal{F}(u_{2})\|_{\gamma-\mu}\\
		\leq & \|\chi_{R}(\|u_{1}\|_{\gamma})\mathcal{F}(u_{1})- \chi_{R}(\|u_{2}\|_{\gamma})\mathcal{F}(u_{1})\|_{\gamma-\mu}+\|\chi_{R}(\|u_{2}\|_{\gamma})\mathcal{F}(u_{1})- \chi_{R}(\|u_{2}\|_{\gamma})\mathcal{F}(u_{2})\|_{\gamma-\mu}\\
		\leq & C\|u_{1}-u_{2}\|_{\gamma}(R+1)^{3}+C\|u_{1}-u_{2}\|_{\gamma}(R+1)^{2},
	\end{align*}
	where $C$ is a positive constant.
	
	\begin{lemma}[Global existence for the truncated equation]
		\label{lem005}
		Under Assumptions~\ref{assu1}--\ref{assu5}, for every $R>0$, $u_0\in\cH^\gamma$, and finite $T>0$, the equation
		\begin{equation}\label{eq0021}
			\dd u^R_t=\bigl[\A u^R_t+N_R(u^R_t)\bigr]\dd t
			+G(u^R_t)\dd\mathbf B^H_t,
			\qquad u^R_0=u_0,
		\end{equation}
		has a unique mild solution on $[0,T]$, with
		\[
		(u^R,G(u^R))\in\D^{2\alpha}_{B^H,\gamma}([0,T]).
		\]
	\end{lemma}
	
	\begin{proof}
		We can check our assumptions satisfy the requirements of Theorem 3.9 in  \cite{HesseNeamtu2022}. Therefore,  the unique solution exists  on the interval $[0,T]$.
	\end{proof}
	
	\begin{theorem}[Local well-posedness]\label{thm001}
		Under Assumptions~\ref{assu1}--\ref{assu5}, for every $u_0\in\cH^\gamma$ and $\varepsilon\in(0,1]$, almost surely there exists a time $\tau\in(0,T]$ such that \eqref{eq1001} has a unique local mild solution on $[0,\tau]$. More precisely,
		\[
		\bigl(u,\varepsilon^{2H}G(u)\bigr)
		\in\D^{2\alpha}_{B^H,\gamma}([0,\tau]),
		\]
		and, for $0\leq t\leq\tau$,
		\begin{align}
			u_t={}&S(t)u_0
			+\int_0^t S(t-r)\bigl[\varepsilon^2\Lop u_r+\F(u_r)\bigr]\,\dd r
			+\varepsilon^{2H}\int_0^t S(t-r)G(u_r)\,\dd\mathbf B^H_r.
			\label{eq0022}
		\end{align}
	\end{theorem}
	
	\begin{proof}
		We assume $\varepsilon=1$ without loss of generality. 
		Choose $R>\|u_0\|_\gamma$ and let $u^R$ be the global mild solution
		of the truncated equation from Lemma \ref{lem005}. Define its first
		exit time from the open ball of radius $R$ by
		\[
		\tau_R=\inf\bigl\{t\in[0,T]:\|u^R_t\|_\gamma\ge R\bigr\}\wedge T,
		\qquad\inf\varnothing:=+\infty.
		\]
		Since $u^R\in C([0,T];\cH^\gamma)$ and its initial norm is
		strictly smaller than $R$, continuity ensures that there is a positive interval on which
		$\|u^R_t\|_\gamma<R$ for every sample
		path. Consequently, $\tau_R>0$ almost surely.
		For every $t\in[0,\tau_R]$ one has $\|u^R_t\|_\gamma\le R$;
		in particular, $\chi_R(\|u^R_t\|_\gamma)=1$. Hence
		$\F_R(u^R_t)=\F(u^R_t)$ on this interval. The truncated equation satisfies
		\begin{align*}
			u^R_t={}&S(t)u_0+\int_0^tS(t-r)
			[\Lop u^R_r+\F(u^R_r)]\,\dd r
			+\int_0^tS(t-r)G(u^R_r)\,\dd\mathbf B^H_r,
			\qquad 0\le t\le\tau_R.
		\end{align*}
		Thus $u=u^R|_{[0,\tau_R]}$ solves the untruncated
		equation on a strictly positive random interval, and its controlled
		rough path regularity follows from that of $u^R$ by restriction.
		Uniqueness of $u$ follows  from the uniqueness of $u^{R}$.
	\end{proof}
	
	\section{Multiscale analysis and amplitude equations}
	\label{sec:amplitude}
	
	Define the rescaled rough path $
	\widetilde{\mathbf B}^H
	=\bigl(\widetilde B^H,\widetilde{\mathbb B}^H\bigr) $ by $
	\widetilde B^H_t
	:=\varepsilon^{2H}B^H_{\varepsilon^{-2}t},
	\widetilde{\mathbb B}^H_{s,t}
	:=\varepsilon^{4H}
	\mathbb B^H_{\varepsilon^{-2}s,\varepsilon^{-2}t}.
	$ We note $\widetilde{\mathbf B}^H$ has the same law as $\mathbf B^H$ on every fixed finite interval.
	
	Let $u_{t}=\varepsilon a(\varepsilon^{2}t)+\varepsilon \psi(\varepsilon^{2}t),~a\in \mathcal{N}, \psi\in\mathcal{S}$.    Then, we have
	\begin{align*}
		a_{t}=a_{0}+\int^{t}_{0} [\mathcal{L}_{c} a_{r} +\mathcal{F}_{c}(a_{r}+\psi_{r} )]\dd r+\varepsilon^{-1}\int^{t}_{0}G_{c}(\varepsilon a_{r}+\varepsilon \psi_{r})\dd \widetilde{\mathbf B}_{r}^{H},
	\end{align*}
	and
	\begin{align*}
		\psi_{t}&=S(\varepsilon^{-2}t)\psi_{0}+\int^{t}_{0}S(\varepsilon^{-2}(t-r)) [\mathcal{L}_{s} \psi_{r} +\mathcal{F}_{s}(a_{r}+\psi_{r} )]\dd r\\
		&~~~+\varepsilon^{-1}\int^{t}_{0}S(\varepsilon^{-2}(t-r))G_{s}(\varepsilon a_{r}+\varepsilon \psi_{r})\dd \widetilde{\mathbf B}_{r}^{H}. 
	\end{align*}
	
	Since $G(0)=0$ and $D_{c}G(0)\psi=0$, the leading term in $\varepsilon^{-1}G_c(\varepsilon (a+\psi))$ is $DG_c(0)a$. Neglecting the stable component in the center equation therefore leads to the amplitude equation
	\begin{equation*}
		z_t
		=a_0+\int_0^t
		\bigl[\Lop_c z_r+\F_c(z_r)\bigr]\dd r
		+\int_0^tDG_c(0)z_r\dd\widetilde{\mathbf B}^H_r.
	\end{equation*}
	The process $z$ takes values in $\mathcal N$. The Global existence and the required bounds for $z$ will be established below. Define $g_{t}=z_t+S(\varepsilon^{-2}t)\psi_0$. Set $(\mathcal{R}_t,\mathcal{R}'_t)= (	u_t-\varepsilon g_{\varepsilon^2t},\varepsilon^{2H}G(u_t) -\varepsilon^{1+2H}DG_c(0)z_{\varepsilon^2t}). $ Throughout the remainder of this section, choose
	
	$$0<\kappa<\min\left\{\frac{\alpha-\frac13}{4},\,\frac{\alpha-\sigma}{9},\,\frac{1-2\alpha}{4}\right\},\qquad \tilde\alpha:=\alpha-4\kappa.$$
	The choices imply
	$$\frac13<\tilde\alpha<\alpha,\qquad \alpha-\sigma-\frac{17\kappa}{2}>0,\qquad 3\tilde\alpha-2\alpha-\frac\kappa2>0.$$
	Write
	$$X:=\widetilde B^H,\qquad \XX:=\widetilde{\mathbb B}^H,\qquad \X:=(X,\XX),\qquad v_t:=a_t+\psi_t=\varepsilon^{-1}u_{\varepsilon^{-2}t}.$$
	The Gubinelli derivatives with respect to $X$ are
	$$a'_t=\varepsilon^{-1}G_c(\varepsilon v_t),\qquad \psi'_t=\varepsilon^{-1}G_s(\varepsilon v_t),\qquad v'_t=a'_t+\psi'_t=\varepsilon^{-1}G(\varepsilon v_t).$$
	For the following the pathwise estimates, introduce  a set
	$$\Omega_\varepsilon^X :=\left\{\omega\in\Omega: \exp\!\left(T^\alpha\norm{X}_{\alpha;[0,T]}\right) \leq\varepsilon^{-\kappa}\right\}.$$
	
	\begin{theorem}\label{theo010}
		Suppose that Assumptions~\ref{assu1}--\ref{assu5} hold, with $\kappa$ and $\tilde\alpha$ chosen above. For all sufficiently small $\varepsilon>0$, let $u_0\in\cH^\gamma$ satisfy $\norm{u_0}_\gamma \leq\varepsilon^{1-\kappa/3}.$ Then, there exists a subset $\Omega_0$ for all $p>1$ such that $\mathbb P(\Omega_0) \geq1-C_{p}\varepsilon^{p\kappa/3},$ on which $\big\|(\mathcal R,\mathcal R')\big\| ^{(\alpha,\tilde\alpha)}_{B^H,\gamma;[0,T\varepsilon^{-2}]} \leq C\varepsilon^{1+2\alpha-12\kappa},$ where $C$ and $C_{p}$ are positive constants independent of $\varepsilon$.
	\end{theorem}
	
	\subsection{Estimates for the stable component}
	
	For $0\leq t\leq T$, set
	\begin{align*}
		\big\|(\psi,\psi')\big\|^{(\alpha,\tilde\alpha,\varepsilon)}
		_{X,\gamma;[0,t]}
		:=&\norm{\psi}_{\infty,\gamma;[0,t]}
		+\norm{\psi'}_{\infty,\gamma-\alpha;[0,t]}
		+\varepsilon^{2\tilde\alpha}
		\norm{\psi'}_{\tilde\alpha,\gamma-2\alpha;[0,t]}
		+\varepsilon^{2\tilde\alpha}
		\norm{R^\psi}_{\tilde\alpha,\gamma-\alpha;[0,t]}\\
		&+\varepsilon^{4\tilde\alpha}
		\norm{R^\psi}_{2\tilde\alpha,\gamma-2\alpha;[0,t]},
	\end{align*}
	and
	\begin{align*}
		\tau:=\inf\Bigl\{t\in[0,T]:
		\max\bigl\{\big\|(a,a')\big\|^{(\alpha,\tilde\alpha)}
		_{X,\gamma;[0,t]},\|
		(\psi,\psi')\big\|^{(\alpha,\tilde\alpha,\varepsilon)}
		_{X,\gamma;[0,t]}\bigr\}
		\geq\varepsilon^{-3\kappa}\Bigr\}\wedge T.
	\end{align*}
	The cutoff technique can ensure that $(a,\psi)$ has the mild solution on $[0,\tau]$.
	
	Decompose the stable component as
	$\psi_t=S(\varepsilon^{-2}t)\psi_0+J_t+I_t,$
	where
	\begin{equation}\label{eq0050}
		J_t:=\int_0^t S(\varepsilon^{-2}(t-r)) \bigl[\Lop_s\psi_r+\F_s(v_r)\bigr]\,\dd r
	\end{equation}
	and
	\begin{equation}\label{eq0051}
		I_t:=\varepsilon^{-1}\int_0^t S(\varepsilon^{-2}(t-r)) G_s(\varepsilon v_r)\,\dd\X_r.
	\end{equation}
	Their Gubinelli derivatives are
	$J'_t=0$, $I'_t=\varepsilon^{-1}G_s(\varepsilon v_t)=\psi'_t.$
	\begin{lemma}
		\label{lems001}
		Let $J$ be defined by \eqref{eq0050}. Then, $(J,J')=(J,0)\in\D^{2\alpha}_{X,\gamma}([0,\tau])$ and
		\begin{align*}
			\norm{J}_{\infty,\gamma;[0,\tau]} \leq C\varepsilon^{2-9\kappa},~
			\norm{R^J}_{\tilde\alpha,\gamma-\alpha;[0,\tau]} \leq C\varepsilon^{2-2\tilde\alpha-9\kappa},~
			\norm{R^J}_{2\tilde\alpha,\gamma-2\alpha;[0,\tau]} \leq C\varepsilon^{2-4\tilde\alpha-9\kappa}.
		\end{align*}
	\end{lemma}
	
	\begin{proof}
		Set $f_r:=\Lop_s\psi_r+\F_s(v_r)$. It follows from Assumptions \ref{assu2} and \ref{assu3} that
		$$\norm{f}_{\infty,\gamma-\mu;[0,\tau]} \leq C\left(\norm{\psi}_{\infty,\gamma;[0,\tau]} +\norm{v}_{\infty,\gamma;[0,\tau]}^3\right) \leq C\varepsilon^{-9\kappa}.$$
		Since $\mu<1$, for $r\leq \tau$,
		$$
		\begin{aligned}
			\norm{J_r}_\gamma &\leq C\varepsilon^{-9\kappa} \int_0^r(\varepsilon^{-2}(r-q))^{-\mu} e^{-\lambda\varepsilon^{-2}(r-q)}\dd q\\
			&\leq C\varepsilon^{2-9\kappa} \int_0^\infty x^{-\mu}e^{-\lambda x}\dd x\\ &\leq C\varepsilon^{2-9\kappa}.
		\end{aligned}
		$$
		The Gubinelli derivative of $J$ is zero, so  $R^J_{s,r}=J_r-J_s$.
		
		For $0\leq s<r\leq\tau$, let $h=r-s$. Then
		$$R^J_{s,r} =\bigl(S(\varepsilon^{-2}h)-I\bigr)J_s +\int_s^rS(\varepsilon^{-2}(r-q))f_q\,\dd q.$$
		For $i=1,2$, we have
		\begin{align*}
			\norm{\bigl(S(\varepsilon^{-2}h)-I\bigr)J_s}_{\gamma-i\alpha} \leq C(\varepsilon^{-2}h)^{i\tilde\alpha}\norm{J_s}_\gamma
			\leq C\varepsilon^{2-2i\tilde\alpha-9\kappa}h^{i\tilde\alpha}.
		\end{align*}
		For $i=1,2$, because $0\leq\mu-i\alpha<1$ and $1-\mu+i\alpha>i\tilde\alpha$, we have
		\begin{align*}
			\left\|\int_s^rS(\varepsilon^{-2}(r-q))f_q\,\dd q \right\|_{\gamma-i\alpha} &\leq C\varepsilon^{2-9\kappa} \int_0^{\varepsilon^{-2}h}x^{-(\mu-i\alpha)}e^{-\lambda x}\,\dd x\\
			&\leq C\varepsilon^{2-2i\tilde{\alpha}-9\kappa}h^{i\tilde\alpha} \int_0^{\varepsilon^{-2}h}x^{-(\mu-i\alpha+i\tilde\alpha)}e^{-\lambda x}\,\dd x\\
			&\leq C\varepsilon^{2-2i\tilde\alpha-9\kappa}h^{i\tilde\alpha}.
		\end{align*}
		Consequently, for $i=1,2$, it holds
		$\norm{R^J}_{i\tilde\alpha,\gamma-i\alpha;[0,\tau]} \leq C\varepsilon^{2-2i\tilde\alpha-9\kappa}.$
		Replacing $\tilde\alpha$ by $\alpha$ in the preceding argument also gives $(J,0)\in\D^{2\alpha}_{X,\gamma}([0,\tau])$.
	\end{proof}

	\begin{lemma}\label{esr1}
		Let $I$ be defined by \eqref{eq0051}. On $\Omega_\varepsilon^X$,
		it holds $
		\norm{I}_{\infty,\gamma;[0,\tau]}
		\leq C\varepsilon^{2\alpha-4\kappa}.
		$
	\end{lemma}
	
	\begin{proof}
		Set
		$$
		Y_r:=\varepsilon^{-1}G_s(\varepsilon v_r),\qquad
		Y'_r:=DG_s(\varepsilon v_r)v'_r
		=\varepsilon^{-1}DG_s(\varepsilon v_r)G(\varepsilon v_r).
		$$
		Then $(Y,Y')\in\D^{2\alpha}_{X,\gamma-\sigma}([0,\tau])$ and $\Pc Y_r=\Pc Y'_r=0$. For $0\leq s<r\leq\tau$, let
		$$
		\mathscr R^Y_{s,r}
		:=\int_s^r S(\varepsilon^{-2}(r-q))Y_q\,\dd\X_q
		-S(\varepsilon^{-2}(r-s))
		\bigl(Y_sX_{s,r}+Y'_s\XX_{s,r}\bigr).
		$$
		By \eqref{eq:G-growth} and \eqref{eq:G-evaluated},
		\begin{align}\label{eq0090}
			\|Y\|_{\infty,\gamma-\sigma;[0,\tau]}
			+\|Y'\|_{\infty,\gamma-\alpha-\sigma;[0,\tau]}
			\leq C\varepsilon^{-3\kappa}.
		\end{align}
		Using $v_r-v_s=v'_sX_{s,r}+R^v_{s,r}$, we get
		\begin{equation*}
			\norm{v}_{\tilde\alpha,\gamma-\alpha;[0,\tau]}
			\leq C\varepsilon^{-2\tilde\alpha-3\kappa}
			\bigl(1+\norm{X}_{\alpha;[0,\tau]}\bigr).
		\end{equation*}
		The bounded derivative of $DG_s(\cdot)G(\cdot)$ implies
		$$
		\norm{Y'}_{\tilde\alpha,\gamma-2\alpha-\sigma;[0,\tau]}
		\leq C\varepsilon^{-2\tilde\alpha-3\kappa}
		\bigl(1+\norm{X}_{\alpha;[0,\tau]}\bigr).
		$$
		Furthermore, the mean value formula gives
		\begin{align*}
			R^Y_{s,r}={}&\int_0^1 DG_s(\varepsilon v_s+	\theta\varepsilon(v_r-v_s))
			R^v_{s,r}\,\dd\theta\\
			&+\int_0^1\bigl[DG_s(\varepsilon v_s+	\theta\varepsilon(v_r-v_s))
			-DG_s(\varepsilon v_s)\bigr]v'_s\,\dd\theta\,X_{s,r}.
		\end{align*}
		Thus, by Assumption~\ref{assu5},
		$$
		\norm{R^Y}_{2\tilde\alpha,\gamma-2\alpha-\sigma;[0,\tau]}
		\leq C\left[\varepsilon^{-4\tilde\alpha-3\kappa}
		+\varepsilon^{1-2\tilde\alpha-6\kappa}
		\bigl(1+\norm{X}_{\alpha;[0,\tau]}\bigr)^2\right].
		$$
		Since $\X$ is scalar and geometric, and by the definition of $\Omega_\varepsilon^X$, for every fixed $m\geq0$,
		\begin{equation}\label{eqq005}
			\norm{\XX}_{2\alpha;[0,\tau]}
			\leq \tfrac12\norm{X}_{\alpha;[0,\tau]}^2,
			\qquad
			\bigl(1+\norm{X}_{\alpha;[0,\tau]}\bigr)^m
			\leq C_{m,T}\varepsilon^{-\kappa}.
		\end{equation}
		Then,
		$$
		\norm{R^Y}_{2\tilde\alpha,\gamma-2\alpha-\sigma;[0,\tau]}
		\leq C_T\varepsilon^{-4\tilde\alpha-3\kappa}.
		$$
		
		For $0\leq s<t\leq\tau$, take $h=t-s$ and define
		$$
		\mathscr R^Y_{s,t}:=
		\int_s^tS(\varepsilon^{-2}(t-r))Y_r\,\dd\X_r
		-S(\varepsilon^{-2}h)\bigl(Y_sX_{s,t}+Y'_s\XX_{s,t}\bigr).
		$$
		We choose $\eta:=2\alpha+\sigma$ and $\delta:=2\tilde\alpha+\alpha-1-\frac\kappa2$, which ensures $\delta\geq0$ and $\eta-1<\delta<2\tilde\alpha+\alpha-1$. Applying Lemma \ref{rri} with base regularity $\gamma-\sigma$ and $k=\varepsilon^{-2}$, and using the above estimates, we obtain
		\begin{align*}
			\norm{\mathscr R^Y_{s,t}}_{\gamma-2\alpha-\sigma+\eta}
			\leq{}& C\varepsilon^{2\eta-4\kappa}
			(h\wedge\varepsilon^2)^{1-\eta+\delta}
			\Bigl[\varepsilon^{-4\tilde\alpha}h^{\kappa/2}
			+\varepsilon^{-2\tilde\alpha}h^{\alpha-\tilde\alpha+\kappa/2}\\
			&\qquad+\varepsilon^{-4\alpha}
			h^{2(\alpha-\tilde\alpha)+\kappa/2}
			+\varepsilon^{-2\alpha}
			h^{2(\alpha-\tilde\alpha)+\kappa/2}\Bigr].
		\end{align*}
		For $h\leq\varepsilon^2$, we derive
		\begin{align*}
			\|\mathscr R^Y_{s,t}\|_\gamma
			\leq C\varepsilon^{-4\kappa}
			\bigl(\varepsilon^{2\alpha}
			+\varepsilon^{4\alpha}
			+\varepsilon^{2\alpha}+\varepsilon^{4\alpha}\bigr)
			\leq C\varepsilon^{2\alpha-4\kappa}.
		\end{align*}
		Moreover, we have
		$
		\norm{S(\varepsilon^{-2}h)Y_sX_{s,t}}_\gamma
		\leq C\varepsilon^{2\alpha-4\kappa},
		\norm{S(\varepsilon^{-2}h)Y'_s\XX_{s,t}}_\gamma
		\leq C\varepsilon^{4\alpha-4\kappa}.
		$
		It follows that
		\begin{equation}\label{eq:local-stable-I}
			\sup_{\substack{0\leq s<t\leq\tau\\t-s\leq\varepsilon^2}}
			\norm{\int_s^tS(\varepsilon^{-2}(t-r))Y_r\,\dd\X_r}_\gamma
			\leq C\varepsilon^{2\alpha-4\kappa}.
		\end{equation}
		For $t\leq\tau$, let $ N:=\left\lceil\frac{t}{\varepsilon^2}\right\rceil, ~ t_j:=(t-j\varepsilon^2)\vee0,
		\quad j=0,\ldots,N.
		$ We have
		\begin{align*}
			I_t
			&=\sum_{j=0}^{N-1}
			\int_{t_{j+1}}^{t_j}
			S(\varepsilon^{-2}(t-r))Y_r\,\dd\X_r\\
			&=\sum_{j=0}^{N-1}
			S(\varepsilon^{-2}(t-t_j))
			\int_{t_{j+1}}^{t_j}
			S(\varepsilon^{-2}(t_j-r))Y_r\,\dd\X_r.
		\end{align*}
		Since $t_j-t_{j+1}\leq\varepsilon^2$ and $t-t_j=j\varepsilon^2$, it follows from
		\eqref{eqq003} and
		\eqref{eq:local-stable-I} that
		\begin{align*}
			\norm{I_t}_\gamma
			&\leq
			\sum_{j=0}^{N-1}
			\norm{S(\varepsilon^{-2}(t-t_j))\Ps}
			_{\mathcal L(\mathcal H^\gamma)}
			\left\|
			\int_{t_{j+1}}^{t_j}
			S(\varepsilon^{-2}(t_j-r))Y_r\,\dd\X_r
			\right\|_\gamma\\
			&\leq
			C\varepsilon^{2\alpha-4\kappa}
			\sum_{j=0}^{N-1}
			e^{-\lambda\varepsilon^{-2}(t-t_j)}\\
			&=
			C\varepsilon^{2\alpha-4\kappa}
			\sum_{j=0}^{N-1}e^{-\lambda j}\\
			&\leq
			C\varepsilon^{2\alpha-4\kappa}.
		\end{align*}
		Taking the supremum over $t\in[0,\tau]$ completes the proof.
	\end{proof}
	
	\begin{lemma}\label{lems017}
		Let $I$ be defined by \eqref{eq0051}, with $I'=Y$, and set $R^I_{s,t}:=I_t-I_s-Y_sX_{s,t}$. On $\Omega_\varepsilon^X$, it holds
		\begin{align*}
			\norm{I}_{\tilde\alpha,\gamma-\alpha;[0,\tau]}
			\leq C_T\varepsilon^{2\alpha-2\tilde\alpha-4\kappa},~~
			\norm{R^I}_{2\tilde\alpha,\gamma-2\alpha;[0,\tau]}
			\leq C_T\varepsilon^{2\alpha-4\tilde\alpha-4\kappa}.
		\end{align*}
	\end{lemma}
	
	\begin{proof}
		We remain  the notation $Y,Y'$ and $\mathscr R^Y$ from the proof of Lemma \ref{esr1}. We first estimate the H\"{o}lder seminorm of $I$. For $0\leq s<t\leq\tau$, take $h=t-s$. We have
		\begin{align*}
			I_t-I_s=(S(\varepsilon^{-2}h)-I)I_s
			+S(\varepsilon^{-2}h)(Y_sX_{s,t}+Y'_s\XX_{s,t})
			+\mathscr R^Y_{s,t}.
		\end{align*}
		By \eqref{eqq001},
		\eqref{eqq003},  \eqref{eq0090}, \eqref{eqq005} and Lemma \ref{esr1}, we can derive
		\begin{align*}
			\norm{(S(\varepsilon^{-2}h)-I)I_s}_{\gamma-\alpha}+\norm{S(\varepsilon^{-2}h)Y_sX_{s,t}}_{\gamma-\alpha}
			&\leq C_{T}\varepsilon^{2\alpha-2\tilde\alpha-4\kappa}
			h^{\tilde\alpha},\\
			\norm{S(\varepsilon^{-2}h)Y'_s\XX_{s,t}}_{\gamma-\alpha}
			&\leq C_T\varepsilon^{4\alpha-2\tilde\alpha-4\kappa}
			h^{\tilde\alpha}.
		\end{align*}
		To bound $\mathscr R^Y_{s,t}$, we can use Lemma~\ref{rri} with base regularity $\gamma-\sigma$, $\eta=\alpha+\sigma$ and $\delta=0$. In \eqref{eq009}, apply $(h\wedge\varepsilon^2)^{a+b}\leq h^a\varepsilon^{2b}$ with
		\begin{align*}
			a_1&=1-\alpha-\tilde\alpha,\qquad
			a_2=1-2\alpha,\qquad
			a_3=a_4=1+\tilde\alpha-3\alpha,\\
			b_j&=1-\alpha-\sigma-a_j,\qquad j=1,2,3,4.
		\end{align*}
		By choosing such parameters, we can obtain
		\begin{align*}
			\norm{\mathscr R^Y_{s,t}}_{\gamma-\alpha}
			\leq C\varepsilon^{-4\kappa}
			\Bigl(\varepsilon^{2\alpha-2\tilde\alpha}
			+\varepsilon^{4\alpha-2\tilde\alpha}
			+\varepsilon^{2\alpha-2\tilde\alpha}
			+\varepsilon^{4\alpha-2\tilde\alpha}\Bigr)
			h^{\tilde\alpha}.
		\end{align*}
		Therefore, it holds
		$
		\norm{I}_{\tilde\alpha,\gamma-\alpha;[0,\tau]}
		\leq C_T\varepsilon^{2\alpha-2\tilde\alpha-4\kappa}.
		$
		
		We  next estimate the $2\tilde\alpha$-H\"{o}lder seminorm of $R^{I}$. We note
		\begin{align*}
			R^I_{s,t}=(S(\varepsilon^{-2}h)-I)I_s
			+(S(\varepsilon^{-2}h)-I)Y_sX_{s,t}
			+S(\varepsilon^{-2}h)Y'_s\XX_{s,t}
			+\mathscr R^Y_{s,t}.
		\end{align*}
		The bounds of the first three terms are as follows
		\begin{align*}
			\norm{(S(\varepsilon^{-2}h)-I)I_s}_{\gamma-2\alpha}+	\norm{(S(\varepsilon^{-2}h)-I)Y_sX_{s,t}}_{\gamma-2\alpha}
			&\leq C\varepsilon^{2\alpha-4\tilde\alpha-4\kappa}h^{2\tilde\alpha},\\
			\norm{S(\varepsilon^{-2}h)Y'_s\XX_{s,t}}_{\gamma-2\alpha}
			&\leq C\varepsilon^{4\alpha-4\tilde\alpha-4\kappa}h^{2\tilde\alpha}.
		\end{align*}
		Apply Lemma~\ref{rri} to $\mathscr R^Y$ with base regularity $\gamma-\sigma$, $\eta=\sigma$, and $\delta=0$, we obtain 
		\begin{align*}
			\norm{\mathscr R^Y_{s,t}}_{\gamma-2\alpha}
			&\leq C_T\varepsilon^{2\alpha-4\tilde\alpha-4\kappa}h^{2\tilde\alpha}.
		\end{align*}
		Combining the preceding estimates, we get
		$
		\norm{R^I}_{2\tilde\alpha,\gamma-2\alpha;[0,\tau]}
		\leq C\varepsilon^{2\alpha-4\tilde\alpha-4\kappa}.
		$
	\end{proof}
	
	\begin{lemma}\label{esr2}
		Let $I'=Y$, and define $
		\mathcal E_t:=I'_t-DG_s(0)S(\varepsilon^{-2}t)\psi_0.
		$ Then, $(\mathcal E,Y')\in\D^{2\alpha}_{X,\gamma-\sigma}([0,\tau])$ with remainder $R^{\mathcal E}_{s,t}:=\mathcal E_t-\mathcal E_s-Y'_sX_{s,t}$. On $\Omega_\varepsilon^X$,
		\begin{align*}
			\norm{\mathcal E}_{\infty,\gamma-\sigma;[0,\tau]}
			&\leq C_T\varepsilon^{2\alpha-4\kappa},~~
			\norm{\mathcal E}_{\tilde\alpha,\gamma-2\alpha;[0,\tau]}
			\leq C_T\varepsilon^{2\alpha-2\tilde\alpha-4\kappa},\\
			\norm{R^{\mathcal E}}_{2\tilde\alpha,
				\gamma-2\alpha-\sigma;[0,\tau]}
			&\leq C_T\varepsilon^{2\alpha-4\tilde\alpha-4\kappa}.
		\end{align*}
	\end{lemma}
	
	\begin{proof}
		It is obvious that $(DG_s(0)S(\varepsilon^{-2}t)\psi_0,0)\in\D^{2\alpha}_{X,\gamma-\sigma}([0,\tau])$. Then,
		\begin{align*}
			(\mathcal E,Y')=(Y,Y')-(DG_s(0)S(\varepsilon^{-2}t)\psi_0,0)
			\in\D^{2\alpha}_{X,\gamma-\sigma}([0,\tau]).
		\end{align*}
		
		Let us estimate $\mathcal{E}$. Set $
		\Phi_\varepsilon(v)
		:=\varepsilon^{-1}G_s(\varepsilon v)-DG_s(0)v. $ Since $DG_s(0)\Pc=0$ and $v_{t}=a_{t}+S(\varepsilon^{-2}t)\psi_0+J_{t}+I_{t}$, we rewrite
		$
		\mathcal E_t=DG_s(0)(J_t+I_t)+\Phi_\varepsilon(v_{t}).
		$
		Since $G_s(0)=0$, Taylor's formula yields
		\begin{align*}
			\Phi_\varepsilon(v)
			=\varepsilon\int_0^1(1-\theta)
			D^2G_s(\theta\varepsilon v)[v,v]\,\dd\theta.
		\end{align*}
		Thus, it holds by Assumption \ref{assu5},
		\begin{align}\label{eq0061}
			\norm{\Phi_\varepsilon(v)}_{\infty,\gamma-\sigma;[0,\tau]}
			\leq C\varepsilon^{1-6\kappa}.
		\end{align}
		Next, for $0\leq s<t\leq\tau$, we also have
		\begin{align*}
			\Phi_\varepsilon(v_t)-\Phi_\varepsilon(v_s)
			&=\int_0^1
			\Big[
			DG_s\bigl(\varepsilon(v_s+\theta(v_t-v_s))\bigr)
			-DG_s(0)
			\Big](v_t-v_s)\,\dd\theta.
		\end{align*}
		Using Assumption \ref{assu5} again, we obtain
		\begin{align}\label{eq0062}
			\norm{\Phi_\varepsilon(v)}_{\tilde\alpha,\gamma-2\alpha;[0,\tau]}
			\leq C\varepsilon^{1-2\tilde\alpha-7\kappa}.
		\end{align}
		
		Now, 		by Lemma \ref{lems001}, Lemma \ref{esr1},
		\eqref{eq0061}, we have
		$
		\norm{\mathcal E}_{\infty,\gamma-\sigma;[0,\tau]}
		\leq  C\varepsilon^{2\alpha-4\kappa} .
		$
		Lemma \ref{lems001}, 	Lemma~\ref{lems017} and \eqref{eq0062} yield
		$
		\norm{\mathcal E}_{\tilde\alpha,\gamma-2\alpha;[0,\tau]}
		\leq  C\varepsilon^{2\alpha-2\tilde\alpha-4\kappa}.
		$
		It remains to estimate $R^{\mathcal E}$. Since $DG_s(0)\Pc=0$, we have
		$
		Y'_t=DG_s(0)Y_t+D\Phi_\varepsilon(v_t)v'_t,
		$
		from which
		$
		R^{\mathcal E}_{s,t}
		=DG_s(0)\bigl(R^J_{s,t}+R^I_{s,t}\bigr)
		+R^{\Phi_\varepsilon(v)}_{s,t}.
		$
		For $0\leq s<t\leq\tau$, set $h=t-s$ and $w_\theta:=v_s+\theta(v_t-v_s)$. The mean value formula gives
		\begin{align*}
			R^{\Phi_\varepsilon(v)}_{s,t}
			=\int_0^1 D\Phi_\varepsilon(w_\theta)
			R^v_{s,t}\,\dd\theta+\int_0^1
			\bigl[D\Phi_\varepsilon(w_\theta)
			-D\Phi_\varepsilon(v_s)\bigr]
			v'_s\,\dd\theta\,X_{s,t}.
		\end{align*}
		By Assumption \ref{assu5}, the first integral is bounded by
		$
		\norm{\int_0^1 D\Phi_\varepsilon(w_\theta)
			R^v_{s,t}\,\dd\theta}_{\gamma-2\alpha-\sigma}
		\leq
		C\varepsilon^{1-4\tilde\alpha-6\kappa}h^{2\tilde\alpha}.
		$
		Using Assumption \ref{assu5} again, we can bound the second integral as
		\begin{align*}
			\norm{\int_0^1
				\bigl[D\Phi_\varepsilon(w_\theta)
				-D\Phi_\varepsilon(v_s)\bigr]
				v'_s\,\dd\theta\,X_{s,t}}_{\gamma-2\alpha-\sigma}
			\leq&
			C\varepsilon
			\norm{v_t-v_s}_{\gamma-2\alpha}
			\norm{v'_s}_{\gamma-2\alpha}|X_{s,t}|\\
			\leq&
			C\varepsilon^{1-2\tilde\alpha-6\kappa}
			\bigl(1+\norm{X}_{\alpha;[0,\tau]}\bigr)
			\norm{X}_{\alpha;[0,\tau]}
			h^{\tilde\alpha+\alpha}\\
			\leq&
			C\varepsilon^{1-2\tilde\alpha-6\kappa}
			\bigl(1+\norm{X}_{\alpha;[0,\tau]}\bigr)^2
			h^{2\tilde\alpha}.
		\end{align*}
		Combining these estimates together with
		\eqref{eqq005}, we obtain
		$
		\norm{R^{\Phi_\varepsilon(v)}_{s,t}}_{\gamma-2\alpha-\sigma}
		\leq C\varepsilon^{1-4\tilde\alpha-7\kappa}h^{2\tilde\alpha}.
		$
		Consequently, it follows from Lemmas \ref{lems001} and \ref{lems017} that
		$
		\norm{R^{\mathcal E}}_{2\tilde\alpha,
			\gamma-2\alpha-\sigma;[0,\tau]}
		\leq C\varepsilon^{2\alpha-4\tilde\alpha-4\kappa}.
		$
	\end{proof}
	
	\begin{lemma}\label{lems005}
		Let $I$ be defined by \eqref{eq0051}, and set
		\begin{align*}
			Z_t&:=I_t-\int_0^t S(\varepsilon^{-2}(t-r))
			DG_s(0)S(\varepsilon^{-2}r)\psi_0\,\dd\X_r,\\
			Z'_t&:=I'_t-DG_s(0)S(\varepsilon^{-2}t)\psi_0.
		\end{align*}
		Then $(Z,Z')$ is a controlled rough path. On $\Omega_\varepsilon^X$, we further have
		\begin{align*}
			\norm{Z}_{\infty,\gamma;[0,\tau]}
			&\leq C\varepsilon^{4\alpha-5\kappa},~~
			\norm{Z'}_{\infty,\gamma-\alpha;[0,\tau]}
			\leq C\varepsilon^{2\alpha-4\kappa},~~
			\norm{Z'}_{\tilde\alpha,\gamma-2\alpha;[0,\tau]}
			\leq C\varepsilon^{2\alpha-2\tilde\alpha-4\kappa},\\
			\norm{R^Z}_{\tilde\alpha,\gamma-\alpha;[0,\tau]}
			&\leq C\varepsilon^{2\alpha-5\kappa},~~
			\norm{R^Z}_{2\tilde\alpha,\gamma-2\alpha;[0,\tau]}
			\leq C\varepsilon^{4\alpha-4\tilde\alpha-5\kappa}.
		\end{align*}
	\end{lemma}
	
	\begin{proof}
		Write $k:=\varepsilon^{-2}$, $\mathcal E=Z'$ and $(\mathcal E,Y')\in\D^{2\alpha}_{X,\gamma-\sigma}([0,\tau])$, and
		$
		Z_t=\int_0^t S(k(t-r))\mathcal E_r\,\dd\X_r.
		$
		Lemma \ref{lhn} implies $(Z,Z')=(Z,\mathcal E)\in\D^{2\alpha}_{X,\gamma}([0,\tau])$.
		The two bounds for $Z'$ follow from Lemma \ref{esr2} and the embedding $\cH^{\gamma-\sigma}\hookrightarrow\cH^{\gamma-\alpha}$.
		
		To obtain the remaining bounds, we  recall  some bounds from Lemmas \ref{esr1} and \ref{esr2}:
		\begin{align*}
			\norm{\mathcal E}_{\infty,\gamma-\sigma;[0,\tau]}
			&\leq C\varepsilon^{2\alpha-4\kappa},~~
			\norm{Y'}_{\infty,\gamma-\alpha-\sigma;[0,\tau]}
			\leq C_T\varepsilon^{-3\kappa},\\
			\norm{Y'}_{\tilde\alpha,\gamma-2\alpha-\sigma;[0,\tau]}
			&\leq C_T\varepsilon^{-2\tilde\alpha-3\kappa}
			\bigl(1+\norm{X}_{\alpha;[0,\tau]}\bigr),~~
			\norm{R^{\mathcal E}}_{2\tilde\alpha,
				\gamma-2\alpha-\sigma;[0,\tau]}
			\leq C_T\varepsilon^{2\alpha-4\tilde\alpha-4\kappa}.
		\end{align*}
		For $0\leq s<t\leq\tau$, write $h=t-s$ and define
		\begin{align*}
			\mathscr R^{\mathcal E}_{s,t}
			:=\int_s^t S(k(t-r))\mathcal E_r\,\dd\X_r
			-S(kh)\bigl(\mathcal E_sX_{s,t}+Y'_s\XX_{s,t}\bigr).
		\end{align*}
		For $h\leq\varepsilon^2$, we apply Lemma~\ref{rri} with base regularity $\gamma-\sigma$, $\eta=2\alpha+\sigma$, and $\delta=2\tilde\alpha+\alpha-1-\kappa/2$. These parameter restrictions ensure that these choices are admissible. Using \eqref{eqq005}, we obtain
		$
		\norm{\mathscr R^{\mathcal E}_{s,t}}_\gamma
		\leq C\varepsilon^{4\alpha-5\kappa}.
		$
		Then, since $\norm{S(kh)\mathcal E_sX_{s,t}}_\gamma+\norm{S(kh)Y'_s\XX_{s,t}}\leq  C\varepsilon^{4\alpha-5\kappa}$, we have
		\begin{align*}
			\sup_{\substack{0\leq s<t\leq\tau\\t-s\leq\varepsilon^2}}
			\norm{\int_s^t S(k(t-r))\mathcal E_r\,\dd\X_r}_\gamma
			\leq C\varepsilon^{4\alpha-5\kappa}.
		\end{align*}
		Using  the same argument as in Lemma \ref{esr1}, we obtain
		$
		\norm{Z_t}_\gamma
		\leq 
		C\varepsilon^{4\alpha-5\kappa}.
		$
		Taking the supremum shows the bound for $\|Z\|_{\infty,\gamma;[0,\tau]}$.
		
		We next estimate $\mathscr R^{\mathcal E}$ in the two spatial norms needed for the controlled remainder. For $q\in\{\tilde\alpha,2\tilde\alpha\}$, take
		\begin{align*}
			\eta_q&=
			\begin{cases}
				\alpha+\sigma,&q=\tilde\alpha,\\
				\sigma,&q=2\tilde\alpha,
			\end{cases}\\
			a_1(q)&=1+q-2\tilde\alpha-\alpha,\qquad
			a_2(q)=1+q-\tilde\alpha-2\alpha,\\
			a_3(q)&=a_4(q)=1+q-3\alpha,\qquad
			b_j(q)=1-\eta_q-a_j(q),\quad j=1,2,3,4.
		\end{align*}
		We  note that	all $a_j(q)$ and $b_j(q)$ are nonnegative. Applying Lemma \ref{rri} with base regularity $\gamma-\sigma$, $\eta=\eta_q$  and $\delta=0$,  we obtain
		$
		\norm{\mathscr R^{\mathcal E}_{s,t}}_{\gamma-2\alpha-\sigma+\eta_q}
		\leq C\varepsilon^{4\alpha-2q-5\kappa}h^q.
		$
		Thus, for every $0\leq s<t\leq\tau$,
		\begin{align*}
			\norm{\mathscr R^{\mathcal E}_{s,t}}_{\gamma-\alpha}
			\leq C\varepsilon^{4\alpha-2\tilde\alpha-5\kappa}h^{\tilde\alpha},~~
			\norm{\mathscr R^{\mathcal E}_{s,t}}_{\gamma-2\alpha}
			\leq C\varepsilon^{4\alpha-4\tilde\alpha-5\kappa}h^{2\tilde\alpha}.
		\end{align*}
		
		We note
		$
		R^Z_{s,t}=(S(kh)-I)Z_s
		+(S(kh)-I)\mathcal E_sX_{s,t}+S(kh)Y'_s\XX_{s,t}+\mathscr R^{\mathcal E}_{s,t}.
		$
		On the one hand, for the space  $\cH^{\gamma-2\alpha}$,  using the properties of semigroup, we have
		\begin{align*}
			\norm{(S(kh)-I)Z_s}_{\gamma-2\alpha}
			&\leq C_T\varepsilon^{4\alpha-4\tilde\alpha-5\kappa}h^{2\tilde\alpha},~~
			\norm{(S(kh)-I)
				\mathcal E_sX_{s,t}}_{\gamma-2\alpha}
			\leq C_T\varepsilon^{4\alpha-4\tilde\alpha-5\kappa}h^{2\tilde\alpha},\\
			\norm{S(kh)Y'_s\XX_{s,t}}_{\gamma-2\alpha}
			&\leq C_T\varepsilon^{4\alpha-4\tilde\alpha-4\kappa}h^{2\tilde\alpha}.
		\end{align*}
		Then, we can conclude
		$
		\norm{R^Z}_{2\tilde\alpha,\gamma-2\alpha;[0,\tau]}
		\leq C_T\varepsilon^{4\alpha-4\tilde\alpha-5\kappa}.
		$
		On the other hand, for the space  $\cH^{\gamma-\alpha}$, we similarly obtain
		\begin{align*}
			\norm{(S(kh)-I)Z_s}_{\gamma-\alpha}
			&\leq C_T\varepsilon^{4\alpha-2\tilde\alpha-5\kappa}h^{\tilde\alpha},~~	\norm{(S(kh)-I)\mathcal E_sX_{s,t}}_{\gamma-\alpha}
			\leq C_T\varepsilon^{2\alpha-5\kappa}h^{\tilde\alpha},\\
			\norm{S(kh)Y'_s\XX_{s,t}}_{\gamma-\alpha}
			&\leq C_T\varepsilon^{4\alpha-2\tilde\alpha-4\kappa}h^{\tilde\alpha}.
		\end{align*}
		Then, we get
		$
		\norm{R^Z}_{\tilde\alpha,\gamma-\alpha;[0,\tau]}
		\leq C_T\varepsilon^{2\alpha-5\kappa}.
		$
		Consequently,	we complete the five estimates.
	\end{proof}
	\begin{lemma}\label{lems019}
		Let
		\begin{align*}
			K_t&:=\int_0^t S(\varepsilon^{-2}(t-r))DG_s(0)
			S(\varepsilon^{-2}r)\psi_0\,\dd\X_r,\\
			\ell_t&:=S(\varepsilon^{-2}t)\psi_0+K_t,\qquad
			\ell'_t:=DG_s(0)S(\varepsilon^{-2}t)\psi_0.
		\end{align*}
		Then $(\ell,\ell')$ is a controlled rough path. On $\Omega_\varepsilon^X$, $0\leq s<t\leq T$, $h=t-s$, and any fixed $0<\lambda_0<\lambda_2$,
		\begin{align*}
			&\norm{K_s}_\gamma
			\leq C\varepsilon^{2\alpha-4\kappa/3}
			e^{-\lambda_0\varepsilon^{-2}s},~~
			\norm{\ell_s}_\gamma+\norm{\ell'_s}_{\gamma-\alpha}
			\leq C\varepsilon^{-\kappa/3}
			e^{-\lambda_0\varepsilon^{-2}s},\\
			&\norm{\ell_t-\ell_s}_{\gamma-\alpha}
			+\norm{\ell'_t-\ell'_s}_{\gamma-2\alpha}
			\leq C\varepsilon^{-2\tilde\alpha-\kappa/3}
			e^{-\lambda_0\varepsilon^{-2}s}h^{\tilde\alpha},\\
			&\norm{R^\ell_{s,t}}_{\gamma-j\alpha}
			\leq C\varepsilon^{-2j\tilde\alpha-\kappa/3}
			e^{-\lambda_0\varepsilon^{-2}s}h^{j\tilde\alpha},
			\qquad j=1,2.
		\end{align*}
	\end{lemma}
	\begin{proof}
		Set $k:=\varepsilon^{-2}$, and $y_t:=DG_s(0)S(kt)\psi_0$. Semigroup properties yield
		\begin{align*}
			\norm{y_s}_{\gamma-\sigma}
			&\leq C\norm{\psi_0}_\gamma e^{-\lambda_0ks},\\
			\norm{y_t-y_s}_{\gamma-j\alpha-\sigma}
			&\leq C\norm{\psi_0}_\gamma k^{j\alpha}
			e^{-\lambda_0ks}h^{j\alpha},\qquad j=1,2,\\
			\norm{y_t-y_s}_{\gamma-j\alpha-\sigma}
			&\leq C\norm{\psi_0}_\gamma k^{j\tilde\alpha}
			e^{-\lambda_0ks}h^{j\tilde\alpha},\qquad j=1,2.
		\end{align*}
		Then, it is clear that $(\ell,\ell')$ is controlled. 
		
		To estimate $K$, we introduce a semigroup $S_0(r):=e^{\lambda_0r}S(r)$. It also satisfies the same semigroup properties with decay rate $\lambda_2-\lambda_0>0$ on stable space $\mathcal{S}$. Set $y_{0,r}:=DG_s(0)S_0(kr)\psi_0$. We note
		$
		e^{\lambda_0kt}K_t
		=\int_0^tS_0(k(t-r))y_{0,r}\,\dd\X_r.
		$
		Let us use	Lemma \ref{rri} with $S_{0}$ and 					$
		\norm{y_0}_{\infty,\gamma-\sigma;[0,T]}	\leq C\norm{\psi_0}_\gamma,~~y'_{0,r}=0,~~
		\norm{R^{y_0}}_{2\tilde\alpha,\gamma-2\alpha-\sigma;[0,T]}
		\leq C k^{2\tilde\alpha}\norm{\psi_0}_\gamma.
		$
		With base regularity $\gamma-\sigma$, $\eta=2\alpha+\sigma$, and $\delta=2\tilde\alpha+\alpha-1-\kappa/2$, it gives, for $h\leq k^{-1}$,
		\begin{align*}
			\left\|\int_s^tS_0(k(t-r))y_{0,r}\,\dd\X_r\right\|_\gamma
			&\leq C\norm{X}_{\alpha;[0,T]}\norm{\psi_0}_\gamma
			k^{-\alpha}.
		\end{align*}
		By similar technique as in Lemma \ref{esr1}, we  deduce
		\begin{align*}
			e^{\lambda_0kt}\norm{K_t}_\gamma
			\leq C\norm{X}_{\alpha;[0,T]}\norm{\psi_0}_\gamma
			k^{-\alpha}\sum_{m\geq0}e^{-(\lambda_2-\lambda_0)m}
			\leq C\varepsilon^{2\alpha-4\kappa/3}.
		\end{align*}
		This proves the bound for $K$. We further have
		$
		\norm{\ell_s}_\gamma
		\leq C\norm{\psi_0}_\gamma
		\bigl(1+\norm{X}_{\alpha;[0,T]}k^{-\alpha}\bigr)
		e^{-\lambda_0ks}.
		$
		It is obvious to get		 $
		\norm{\ell'_s}_{\gamma-\alpha}
		\leq C\varepsilon^{-\kappa/3}
		e^{-\lambda_0\varepsilon^{-2}s}.
		$
		Set
		\begin{align*}
			\mathscr R^y_{s,t}
			:=\int_s^tS(k(t-r))y_r\,\dd\X_r-S(kh)y_sX_{s,t}.
		\end{align*}
		Apply Lemma~\ref{rri} on $[s,t]$ with base regularity $\gamma-\sigma$, $\eta=(2-j)\alpha+\sigma$, and $\delta=0$. Using the same splitting of $(h\wedge k^{-1})$ as in Lemma~\ref{lems017} gives
		\begin{align*}
			\norm{\mathscr R^y_{s,t}}_{\gamma-j\alpha}
			&\leq C\norm{X}_{\alpha;[0,T]}\norm{\psi_0}_\gamma
			k^{j\tilde\alpha-\alpha}
			e^{-\lambda_0ks}h^{j\tilde\alpha},\qquad j=1,2.
		\end{align*}
		We note
		\begin{align*}
			\ell_t-\ell_s
			&=(S(kh)-I)\ell_s+S(kh)y_sX_{s,t}
			+\mathscr R^y_{s,t},\\
			R^\ell_{s,t}
			&=(S(kh)-I)\ell_s+(S(kh)-I)y_sX_{s,t}
			+\mathscr R^y_{s,t}.
		\end{align*}
		Since $\norm{X}_{\alpha;[0,T]}k^{-\alpha}\leq1$, it follows from straightforward calculations that
		\begin{align*}
			\norm{\ell_t-\ell_s}_{\gamma-\alpha}
			+\norm{\ell'_t-\ell'_s}_{\gamma-2\alpha}
			&\leq C\norm{\psi_0}_\gamma k^{\tilde\alpha}
			e^{-\lambda_0ks}h^{\tilde\alpha},\\
			\norm{R^\ell_{s,t}}_{\gamma-2\alpha}
			&\leq C\norm{\psi_0}_\gamma k^{2\tilde\alpha}
			e^{-\lambda_0ks}h^{2\tilde\alpha}.
		\end{align*}
		We also have 
		\begin{align*}
			\|R^\ell_{s,t}\|_{\gamma-\alpha}
			&\leq \|\ell_t-\ell_s\|_{\gamma-\alpha}
			+\|y_s\|_{\gamma-\alpha}|X_{s,t}|\\
			&\leq C\|\psi_0\|_\gamma
			\bigl(k^{\tilde\alpha}+\|X\|_{\alpha;[0,T]}\bigr)
			e^{-\lambda_0ks}h^{\tilde\alpha}\\
			&\leq C\norm{\psi_0}_\gamma k^{\tilde\alpha}
			e^{-\lambda_0ks}h^{\tilde\alpha}.
		\end{align*}
		Finally, substituting $\norm{\psi_0}_\gamma\leq
		\varepsilon^{-\kappa/3}$ proves the lemma.
	\end{proof}
	
	\begin{lemma}\label{lems021}
		Set $E_t:=\psi_t-S(\varepsilon^{-2}t)\psi_0$ and $E'_t:=\psi'_t$. On $\Omega_\varepsilon^X$,
		\begin{align*}
			\norm{E}_{\infty,\gamma;[0,\tau]}
			&\leq C_T\varepsilon^{2\alpha-4\kappa},~~
			\norm{E'}_{\infty,\gamma-\alpha;[0,\tau]}
			\leq C_T\varepsilon^{-\kappa/3},\\
			\norm{E'}_{\tilde\alpha,\gamma-2\alpha;[0,\tau]}
			&\leq C_T\varepsilon^{-2\tilde\alpha-\kappa/3},~~
			\norm{R^E}_{\tilde\alpha,\gamma-\alpha;[0,\tau]}
			\leq C_T\varepsilon^{-4\kappa/3},\\
			\norm{R^E}_{2\tilde\alpha,\gamma-2\alpha;[0,\tau]}
			&\leq C_T\varepsilon^{2\alpha-4\tilde\alpha-4\kappa}.
		\end{align*}
	\end{lemma}
	
	\begin{proof}
		We recall $E=J+I$, $E'=\ell'+Z'$. In view of Lemmas \ref{lems001} and \ref{esr1}, we obtain
		\begin{align*}
			\norm{E}_{\infty,\gamma;[0,\tau]}
			\leq C\left(\varepsilon^{2-9\kappa}
			+\varepsilon^{2\alpha-4\kappa}\right)
			\leq C\varepsilon^{2\alpha-4\kappa}.
		\end{align*}
		The  two bounds for $E'$ follow from Lemmas
		\ref{lems005} and  \ref{lems019}. Using $R^E_{s,t}=J_t-J_s+I_t-I_s-E'_sX_{s,t}$, Lemmas \ref{lems001} and
		\ref{lems017}, we can have
		\begin{align*}
			\norm{R^E}_{\tilde\alpha,\gamma-\alpha;[0,\tau]}
			&\leq\norm{J}_{\tilde\alpha,\gamma-\alpha;[0,\tau]}
			+\norm{I}_{\tilde\alpha,\gamma-\alpha;[0,\tau]}
			+\varepsilon^{-\kappa}\norm{E'}_{\infty,\gamma-\alpha;[0,\tau]}\\
			&\leq C\left(\varepsilon^{2-2\tilde\alpha-9\kappa}
			+\varepsilon^{2\alpha-2\tilde\alpha-4\kappa}
			+\varepsilon^{-4\kappa/3}\right)\\
			&\leq C\varepsilon^{-4\kappa/3}.
		\end{align*}
		
		The identity$R^E=R^J+R^I$, Lemmas \ref{lems001} and
		\ref{lems017} yield
		\begin{align*}
			\norm{R^E}_{2\tilde\alpha,\gamma-2\alpha;[0,\tau]}
			\leq C_T\left(\varepsilon^{2-4\tilde\alpha-9\kappa}
			+\varepsilon^{2\alpha-4\tilde\alpha-4\kappa}\right)
			\leq C_T\varepsilon^{2\alpha-4\tilde\alpha-4\kappa}.
		\end{align*}
		Here $2-2\alpha-5\kappa>0$ and $2\alpha-2\tilde\alpha-4\kappa=4\kappa>0$.
	\end{proof}
	
	\begin{lemma}\label{lems006}
		On $\Omega_\varepsilon^X$,
		\begin{align*}
			\norm{\psi}_{\infty,\gamma;[0,\tau]}
			&\leq C_T\varepsilon^{-\kappa/3},~~
			\norm{\psi'}_{\infty,\gamma-\alpha;[0,\tau]}
			\leq C_T\varepsilon^{-\kappa/3},~~
			\norm{\psi'}_{\tilde\alpha,\gamma-2\alpha;[0,\tau]}
			\leq C_T\varepsilon^{-2\tilde\alpha-\kappa/3},\\
			\norm{R^\psi}_{\tilde\alpha,\gamma-\alpha;[0,\tau]}
			&\leq C_T\varepsilon^{-2\tilde\alpha-\kappa/3},~~
			\norm{R^\psi}_{2\tilde\alpha,\gamma-2\alpha;[0,\tau]}
			\leq C_T\varepsilon^{-4\tilde\alpha-\kappa/3}.
		\end{align*}
	\end{lemma}
	
	\begin{proof}
		Write $\psi_t=S(\varepsilon^{-2}t)\psi_0+E_t$. It is easy to get
		\begin{align*}
			\norm{S(\varepsilon^{-2}\cdot)\psi_0}_{\infty,\gamma;[0,\tau]}
			&\leq C\varepsilon^{-\kappa/3},\\
			\norm{(S(\varepsilon^{-2}(t-s))-I)
				S(\varepsilon^{-2}s)\psi_0}_{\gamma-j\alpha}
			&\leq C\varepsilon^{-2j\tilde\alpha-\kappa/3}
			(t-s)^{j\tilde\alpha},\qquad j=1,2.
		\end{align*}
		Combining these with Lemma \ref{lems021} and $\psi'=E'$ proves the lemma.
	\end{proof}
	
	\subsection{Estimates for the center component}
	We now derive the amplitude equation by separating the leading terms in the center component.  We rewrite
	\begin{align*}
		a_{t}&=a_{0}+\int^{t}_{0} [\mathcal{L}_{c} a_{r} +\mathcal{F}_{c}(a_{r})]\dd r+\int^{t}_{0}DG_{c}(0)a_{r}\dd \X_{r}
		+\mathcal{U}_{t}+\mathcal{V}_{t},
	\end{align*}
	where
	\begin{align*}
		\mathcal{U}_{t}:=\int^{t}_{0} [\mathcal{F}_{c}(a_{r}+\psi_{r}) -\mathcal{F}_{c}(a_{r})]\dd r,~~\mathcal{V}_{t}:=\int^{t}_{0}[\varepsilon^{-1}G_{c}(\varepsilon a_{r}+\varepsilon \psi_{r})-DG_{c}(0)a_{r}]\dd \X_{r}.
	\end{align*}
	We will prove $\mathcal{U}_{t}$ and $\mathcal{V}_{t}$ are higher-order terms. After separating such terms, we can obtain the amplitude equations
	\begin{align*}
		z_t
		=a_0+\int_0^t
		\bigl[\Lop_c z_r+\F_c(z_r)\bigr]\dd r
		+\int_0^tDG_c(0)z_r\dd \X_{r}.
	\end{align*}
	We first establish the existence of $z_{t}$, and then estimate the error between $a_{t}$ and $z_{t}$.
	Set
	$\tilde{a}_{t}=\langle a_{t}, e_{1} \rangle, \tilde{z}_{t}=\langle z_{t}, e_{1} \rangle,
	q_1:=\langle\Lop_c e_1,e_1\rangle,
	q_2:=\langle\F_c(e_1,e_1,e_1),e_1\rangle,
	b:=\langle DG_c(0)e_1,e_1\rangle.
	$
	The scalar amplitude equation satisfies
	\begin{align}\label{eq0101}
		\tilde z_t
		=\tilde a_0+\int_0^t(q_1\tilde z_r+q_2\tilde z_r^3)\,\dd r
		+\int_0^t b\tilde z_r\,\dd\X_r.
	\end{align}
	To estimate this solution, we introduce a  subset
	\begin{align*}
		\Omega_\varepsilon^{a,z}
		:=\left\{\omega\in\Omega:
		\exp\!\left((1+|b|)T^\alpha
		\norm{X}_{\alpha;[0,T]}\right)\leq\varepsilon^{-\kappa/3}\right\}.
	\end{align*}
	Obviously, this subset is contained in $\Omega_\varepsilon^X$. On $\Omega_\varepsilon^{a,z}$, since $X_0=0$, $
	\sup_{t\in[0,T]}e^{|bX_t|}
	\leq\varepsilon^{-\kappa/3}.
	$ Referring to \cite{Peter}, we note by self-similarity and Gaussian exponential integrability of the H\"older norm, for every fixed $p\geq1$,
	\begin{align}\label{eq0111}
		\mathbb P\bigl((\Omega_\varepsilon^{a,z})^c\bigr)
		&\leq\varepsilon^{p\kappa/3}
		\mathbb E\exp\!\left(p(1+|b|)T^\alpha
		\norm{X}_{\alpha;[0,T]}\right)
		\leq C_{p,T,b}\varepsilon^{p\kappa/3}.
	\end{align}
	
	For scalar controlled pairs, we use the notation
	\begin{align*}
		\big\|(x,x')\big\|^{(\alpha,\tilde\alpha)}_{X;I}
		:={}&\norm{x}_{\infty;I}+\norm{x'}_{\infty;I}
		+\norm{x'}_{\tilde\alpha;I}+\norm{R^x}_{\tilde\alpha;I}
		+\norm{R^x}_{2\tilde\alpha;I}.
	\end{align*}
	
	\begin{lemma}\label{lemc1}
		For every $\tilde a_0\in\mathbb R$, the scalar amplitude equation \eqref{eq0101} has a unique controlled solution on $[0,T]$, with $\tilde z_0=\tilde a_0$ and $\tilde z'=b\tilde z$. If $|\tilde a_0|\leq\varepsilon^{-\kappa/3}$, then on $\Omega_\varepsilon^{a,z}$,
		\begin{align*}
			\norm{\tilde z}_{\infty;[0,T]}
			\leq C_T\varepsilon^{-2\kappa/3},~~
			\norm{\tilde z}_{\alpha;[0,T]}
			+\big\|(\tilde z,\tilde z')\big\|^{(\alpha,\tilde\alpha)}_{X;[0,T]}
			\leq C_T\varepsilon^{-2\kappa}.
		\end{align*}
	\end{lemma}
	
	\begin{proof}
		The drift is locally Lipschitz and the diffusion is linear, so the scalar amplitude equation \eqref{eq0101} has a unique local solution. A uniform bound for $\tilde z$ on $[0,T]$ will establish global existence.
		
		By Lemma 2.9 in \cite{CaoGao2024}, we note
		$
		\dd e^{-bX_t}=-b e^{-bX_t}\,\dd\X_t.
		$
		Set $\hat z_t:=e^{-bX_t}\tilde z_t$. The drift integral is continuously differentiable, and both $(e^{-bX},-be^{-bX})$ and $(\tilde z,b\tilde z)$ are controlled by $X$ on every compact interval of local existence. Their diffusion coefficients are controlled as well. Therefore, using Lemma 2.11 in \cite{CaoGao2024}, we obtain
		\begin{align*}
			\dd\hat z_t
			&=q_1\hat z_t\,\dd t
			+q_2e^{2bX_t}\hat z_t^3\,\dd t,\qquad
			\hat z_0=\tilde a_0.
		\end{align*}
		Since $q_2\leq0$,
		$
		\frac{\dd}{\dd t}|\hat z_t|^2
		=2q_1|\hat z_t|^2+2q_2e^{2bX_t}|\hat z_t|^4
		\leq2|q_1||\hat z_t|^2.
		$
		Gronwall's inequality yields
		\begin{align*}
			|\hat z_t|\leq e^{|q_1|T}|\tilde a_0|,
			~~ 0\leq t\leq T.
		\end{align*}
		This bound rules out finite-time explosion and establishes global existence on $[0,T]$.
		
		On $\Omega_\varepsilon^{a,z}$, the initial bound gives
		$
		\norm{\hat z}_{\infty;[0,T]}
		\leq C\varepsilon^{-\kappa/3},
		\norm{\tilde z}_{\infty;[0,T]}
		\leq C\varepsilon^{-2\kappa/3}.
		$
		For $0\leq s<t\leq T$, using $\sup_{r\in[0,T]}e^{|bX_r|}\leq\varepsilon^{-\kappa/3}$, we obtain
		\begin{align*}
			|\hat z_t-\hat z_s|
			=|\int_s^t\left(q_1\hat z_r
			+q_2e^{2bX_r}\hat z_r^3\right)\dd r|
			\leq C\varepsilon^{-5\kappa/3}|t-s|.
		\end{align*}
		Since $\tilde z_t=e^{bX_t}\hat z_t$ and $\tilde z_t-\tilde z_s =e^{bX_t}(\hat z_t-\hat z_s) +\hat z_s\left(e^{bX_t}-e^{bX_s}\right)$, we obtain
		\begin{align*}
			|\tilde z_t-\tilde z_s|
			&\leq\varepsilon^{-\kappa/3}|\hat z_t-\hat z_s|
			+C\varepsilon^{-\kappa/3}|\hat z_s||X_{s,t}|\\
			&\leq C\varepsilon^{-2\kappa}|t-s|
			+C\varepsilon^{-2\kappa/3}
			\norm{X}_{\alpha;[0,T]}|t-s|^\alpha.
		\end{align*}
		As $\tilde z'=b\tilde z$, we have
		$
		R^{\tilde z}_{s,t}
		=\tilde z_t-\tilde z_s-b\tilde z_sX_{s,t}
		=e^{bX_t}(\hat z_t-\hat z_s)+\hat z_s\left(e^{bX_t}-e^{bX_s}
		-be^{bX_s}X_{s,t}\right).
		$
		Taylor's formula yields
		\begin{align*}
			|R^{\tilde z}_{s,t}|
			&\leq\varepsilon^{-\kappa/3}|\hat z_t-\hat z_s|
			+C\varepsilon^{-\kappa/3}|\hat z_s||X_{s,t}|^2\\
			&\leq C\varepsilon^{-2\kappa}|t-s|
			+C\varepsilon^{-2\kappa/3}
			\norm{X}_{\alpha;[0,T]}^2|t-s|^{2\alpha}.
		\end{align*}
		Finally, we prove
		$
		\norm{\tilde z}_{\alpha;[0,T]}
		+\norm{R^{\tilde z}}_{2\alpha;[0,T]}
		\leq C_T\varepsilon^{-2\kappa}.
		$
		Since $\tilde z'=b\tilde z$ and $\tilde\alpha<\alpha$, the desired bounds can be obtained.
	\end{proof}
	
	We next estimate the error terms in the scalar equation corresponding to $a_{t}$. Set
	\begin{align*}
		M_t&:=\langle\F_c(v_t),e_1\rangle-q_2\tilde a_t^3,~~
		\phi_\varepsilon(w)
		:=\left\langle\varepsilon^{-1}G_c(\varepsilon w)
		-DG_c(0)w,e_1\right\rangle,~~
		Q_t:=\phi_\varepsilon(v_t),\\
		Q'_t&:=D\phi_\varepsilon(v_t)v'_t,~~
		U_t:=\int_0^tM_r\,\dd r,~~
		V_t:=\int_0^tQ_r\,\dd\X_r.
	\end{align*}
	Thus,
	\begin{align*}
		\tilde a_t
		&=\tilde a_0+\int_0^t(q_1\tilde a_r+q_2\tilde a_r^3)\,\dd r
		+\int_0^t b\tilde a_r\,\dd\X_r+U_t+V_t,\\
		\tilde a'_t&=b\tilde a_t+Q_t,\qquad U'_t=0,\qquad V'_t=Q_t.
	\end{align*}
	
	\begin{lemma}\label{lemc2}
		On $\Omega_\varepsilon^X$, it holds
		\begin{align*}
			\norm{U}_{\infty;[0,\tau]}
			+\norm{U}_{\tilde\alpha;[0,\tau]}
			\leq C\varepsilon^{2\alpha-10\kappa},~~
			\norm{R^{U}}_{2\tilde\alpha;[0,\tau]}
			\leq C\left(\varepsilon^{2-4\tilde\alpha-19\kappa/3}
			\right).
		\end{align*}
	\end{lemma}
	
	\begin{proof}
		By Lemmas~\ref{lems001} and~\ref{esr1}, we get
		$
		\norm{\psi_r}_\gamma
		\leq C\varepsilon^{-\kappa/3}e^{-\lambda\varepsilon^{-2}r}
		+C\varepsilon^{2\alpha-4\kappa}.
		$
		By	The trilinearity of $\F$, we have 
		$
		|M_r|
		\leq C(|\tilde a_r|^2+\norm{\psi_r}_\gamma^2)
		\norm{\psi_r}_\gamma
		\leq C\varepsilon^{-6\kappa}\norm{\psi_r}_\gamma,
		$
		Thus, we obtain 
		\begin{align*}
			\int_0^\tau|M_r|\,\dd r
			&\leq C\left(\varepsilon^{2-19\kappa/3}
			+\varepsilon^{2\alpha-10\kappa}\right)
			\leq C\varepsilon^{2\alpha-10\kappa}.
		\end{align*}
		For $0<q<1$ and $h=t-s$, we use
		$
		\int_s^t e^{-\lambda\varepsilon^{-2}r}\,\dd r
		\leq C(h\wedge\varepsilon^2)
		\leq C\varepsilon^{2-2q}h^q
		$
		to obtain
		\begin{align*}
			\int_s^t|M_r|\,\dd r
			&\leq C_T\left(\varepsilon^{2-2q-19\kappa/3}
			+\varepsilon^{2\alpha-10\kappa}\right)h^q.
		\end{align*}
		Taking $q=\tilde\alpha$ and $q=2\tilde\alpha$, and using $R^{U}_{s,t}=U_t-U_s$, we can prove  the bounds for $U$.
	\end{proof}
	
	\begin{lemma}\label{lemc101}
		On $\Omega_\varepsilon^X$, it holds
		\begin{align*}
			&\norm{V}_{\infty;[0,\tau]}
			+\norm{V}_{\tilde\alpha;[0,\tau]}
			\leq C\varepsilon^{1-7\kappa},~~\norm{V'}_{\infty;[0,\tau]}
			\leq C\varepsilon^{1-6\kappa},~~
			\norm{V'}_{\tilde\alpha;[0,\tau]}
			\leq C\varepsilon^{1-2\tilde\alpha-7\kappa},\\
			&\norm{R^{V}}_{2\tilde\alpha;[0,\tau]}
			\leq C\varepsilon^{1+2\alpha-4\tilde\alpha-7\kappa}.
		\end{align*}
	\end{lemma}
	\begin{proof}
		Let us start with the analysis of $Q$. We still use $(\ell,\ell')$ from Lemma~\ref{lems019}. Set  $k=\varepsilon^{-2}$, $w:=v-\ell$, and $w':=v'-\ell'$. By the definitions of $\ell$ and $Z$,
		\begin{align*}
			w&=a+J+Z,\qquad w'=a'+Z',\qquad
			R^w=R^a+R^J+R^Z.
		\end{align*}
		Lemma \ref{lems001} implies
		$
		\big\|(J,0)\big\|^{(\alpha,\tilde\alpha)}_{X,\gamma;[0,\tau]}
		\leq C\varepsilon^{15\kappa},
		$
		Lemma \ref{lems005} shows
		$
		\big\|(Z,Z')\big\|^{(\alpha,\tilde\alpha)}_{X,\gamma;[0,\tau]}\leq 
		C\varepsilon^{4\kappa}.
		$
		Therefore,
		\begin{align*}
			\big\|(w,w')\big\|^{(\alpha,\tilde\alpha)}_{X,\gamma;[0,\tau]}
			\leq\big\|(a,a')\big\|^{(\alpha,\tilde\alpha)}_{X,\gamma;[0,\tau]}
			+C\varepsilon^{4\kappa}
			\leq C\varepsilon^{-3\kappa}.
		\end{align*}
		For $0\leq s<t\leq\tau$, write $h=t-s$, $\delta w=w_t-w_s$ and  $\delta\ell=\ell_t-\ell_s$.  We also have
		\begin{align*}
			\norm{\delta w}_{\gamma-2\alpha}
			\leq\norm{w'_s}_{\gamma-2\alpha}|X_{s,t}|+\norm{R^w_{s,t}}_{\gamma-2\alpha}
			\leq C\varepsilon^{-3\kappa}
			(1+\norm{X}_{\alpha;[0,T]})h^{\tilde\alpha}.
		\end{align*}
		
		Assumption \ref{assu5} and Taylor's formula yield, for $x\in\mathcal H^{\gamma-2\alpha}$,
		\begin{align*}
			&|\phi_\varepsilon(x)|
			\leq C\varepsilon\norm{x}_{\gamma-2\alpha}^2,~~
			\|D\phi_\varepsilon(x)\|_{\mathcal L(\mathcal H^{\gamma-2\alpha},\mathbb R)}
			\leq C\varepsilon\norm{x}_{\gamma-2\alpha},\\
			&\|D^2\phi_\varepsilon(x)\|_{\mathcal L^2(\mathcal H^{\gamma-2\alpha};\mathbb R)}
			\leq C\varepsilon,~~
			\|D^3\phi_\varepsilon(x)\|_{\mathcal L^3(\mathcal H^{\gamma-2\alpha};\mathbb R)}
			\leq C\varepsilon^2.
		\end{align*}
		All seminorms below are on $[0,\tau]$ unless indicated otherwise. Split $Q=Q_1+Q_2$, where
		\begin{align*}
			Q_{1,t}:=\phi_\varepsilon(w_t),~~
			Q_{2,t}:=\phi_\varepsilon(v_t)-\phi_\varepsilon(w_t),~~
			Q'_{1,t}:=D\phi_\varepsilon(w_t)w'_t,~~
			Q'_{2,t}:=Q'_t-Q'_{1,t}.
		\end{align*}
		By the properties of $\phi_{\varepsilon}$, we get
		\begin{align*}
			|Q_{1,t}|+|Q'_{1,t}|
			&\leq C\varepsilon\norm{w_t}_{\gamma-2\alpha}
			(\norm{w_t}_{\gamma-2\alpha}+\norm{w'_t}_{\gamma-2\alpha})
			\leq C\varepsilon^{1-6\kappa}
		\end{align*}
		and
		\begin{align*}
			|Q_{1,t}-Q_{1,s}|
			&\leq C\varepsilon(\norm{w_s}_{\gamma-2\alpha}+\norm{w_t}_{\gamma-2\alpha})\norm{\delta w}_{\gamma-2\alpha}\leq C\varepsilon^{1-6\kappa}
			(1+\norm{X}_{\alpha;[0,T]})h^{\tilde\alpha},\\
			|Q'_{1,t}-Q'_{1,s}|
			&=|[D\phi_\varepsilon(w_t)-D\phi_\varepsilon(w_s)]w'_t
			+D\phi_\varepsilon(w_s)(w'_t-w'_s)|\leq C\varepsilon^{1-6\kappa}
			(1+\norm{X}_{\alpha;[0,T]})h^{\tilde\alpha}.
		\end{align*}
		Using $\delta w=w'_sX_{s,t}+R^w_{s,t}$, we get
		\begin{align*}
			R^{Q_1}_{s,t}
			=D\phi_\varepsilon(w_s)R^w_{s,t}+\int_0^1(1-\theta)
			D^2\phi_\varepsilon(w_s+\theta\delta w)
			[\delta w,\delta w]\dd\theta.
		\end{align*}
		which implies
		$
		|R^{Q_1}_{s,t}|
		\leq C\varepsilon\norm{w_s}_{\gamma-2\alpha}\|R^w_{s,t}\|_{\gamma-2\alpha}
		+C\varepsilon\norm{\delta w}_{\gamma-2\alpha}^2\leq C\varepsilon^{1-6\kappa}
		(1+\norm{X}_{\alpha;[0,T]})^2h^{2\tilde\alpha}.
		$
		Thus, the preceding estimates have provided
		\begin{align*}
			\norm{Q_1}_\infty+\|Q'_1\|_\infty
			\leq C\varepsilon^{1-6\kappa},~~
			\norm{Q_1}_{\tilde\alpha}
			+\|Q'_1\|_{\tilde\alpha}
			+\|R^{Q_1}\|_{2\tilde\alpha}
			\leq C\varepsilon^{1-7\kappa}.
		\end{align*}
		
		For $Q_2$, by $v'=w'+\ell'$, we have
		\begin{align*}
			Q_{2,t}
			=\int_0^1D\phi_\varepsilon(w_t+\theta\ell_t)
			[\ell_t]\dd\theta,~~
			Q'_{2,t}
			=[D\phi_\varepsilon(v_t)-D\phi_\varepsilon(w_t)]w'_t
			+D\phi_\varepsilon(v_t)\ell'_t.
		\end{align*}
		Hence, Lemma \ref{lems019} yields
		$
		|Q_{2,t}|+|Q'_{2,t}|
		\leq C\varepsilon^{1-10\kappa/3}e^{-\lambda_0kt}.
		$
		For the H\"{o}lder seminorm, we rewrite
		\begin{align*}
			Q_{2,t}-Q_{2,s}
			=&\int_0^1D\phi_\varepsilon(w_t+\ell_s+\theta\delta\ell)
			[\delta\ell]\dd\theta\\
			&+\int_0^1
			[D\phi_\varepsilon(w_s+\theta\delta w+\ell_s)
			-D\phi_\varepsilon(w_s+\theta\delta w)]
			[\delta w]\,\dd\theta.
		\end{align*}
		Then, by Lemma \ref{lems019}, we derive
		$
		|Q_{2,t}-Q_{2,s}|
		\leq C_T\varepsilon^{1-2\tilde\alpha-10\kappa/3}
		(1+\norm{X}_{\alpha;[0,T]})
		e^{-\lambda_0ks}h^{\tilde\alpha}.
		$
		
		We note
		\begin{align*}
			Q'_{2,t}-Q'_{2,s}
			=&\bigl[D\phi_\varepsilon(v_t)-D\phi_\varepsilon(w_t)-D\phi_\varepsilon(v_s)+D\phi_\varepsilon(w_s)\bigr]w'_t
			+[D\phi_\varepsilon(v_s)-D\phi_\varepsilon(w_s)](w'_t-w'_s)\\
			&+[D\phi_\varepsilon(v_t)-D\phi_\varepsilon(v_s)]\ell'_s
			+D\phi_\varepsilon(v_t)(\ell'_t-\ell'_s).
		\end{align*}
		Since
		\begin{align*}
			&D\phi_\varepsilon(v_t)-D\phi_\varepsilon(w_t)
			-D\phi_\varepsilon(v_s)+D\phi_\varepsilon(w_s)\\
			=&D\phi_\varepsilon(w_t+\ell_t)
			-D\phi_\varepsilon(w_t+\ell_s)+\int_0^1\int_0^1
			D^3\phi_\varepsilon(w_s+\theta\delta w+\rho\ell_s)
			[\delta w,\ell_s,\cdot]\,\dd\rho\,\dd\theta,
		\end{align*}
		we obtain
		\begin{align*}
			\norm{D\phi_\varepsilon(v_t)-D\phi_\varepsilon(w_t)
				-D\phi_\varepsilon(v_s)+D\phi_\varepsilon(w_s)}_{\mathcal L(\mathcal H^{\gamma-2\alpha},\mathbb R)}
			\leq C\varepsilon\norm{\delta\ell}_{\gamma-2\alpha}
			+C\varepsilon^2\norm{\ell_s}_{\gamma-2\alpha}\norm{\delta w}_{\gamma-2\alpha}.
		\end{align*}
		Using  Lemma \ref{lems019} again, we obtain
		$
		|Q'_{2,t}-Q'_{2,s}|
		\leq C\bigl(\varepsilon^{1-2\tilde\alpha-10\kappa/3}
		+\varepsilon^{2-19\kappa/3}\bigr)(1+\norm{X}_{\alpha;[0,T]})
		e^{-\lambda_0ks}h^{\tilde\alpha}.
		$
		
		Write $\delta v= \delta w +\delta \ell$.	For $R^{Q_{2}}$, we use $R^v=R^w+R^\ell$ and Taylor's formula to obtain
		\begin{align*}
			R^{Q_2}_{s,t}
			={}&[D\phi_\varepsilon(v_s)-D\phi_\varepsilon(w_s)]R^w_{s,t}
			+D\phi_\varepsilon(v_s)R^\ell_{s,t}\\
			&+\int_0^1(1-\theta)\Bigl(
			D^2\phi_\varepsilon(v_s+\theta\delta v)[\delta v,\delta v]
			-D^2\phi_\varepsilon(w_s+\theta\delta w)[\delta w,\delta w]
			\Bigr)\dd\theta.
		\end{align*}
		Collecting the above estimates, we have
		\begin{align*}
			|Q_{2,t}|+|Q'_{2,t}|
			&\leq C_T\varepsilon^{1-10\kappa/3}e^{-\lambda_0kt},\\
			|Q_{2,t}-Q_{2,s}|+|Q'_{2,t}-Q'_{2,s}|
			&\leq C_T\varepsilon^{1-2\tilde\alpha-6\kappa}
			(1+\norm{X}_{\alpha;[0,T]})^2
			e^{-\lambda_0ks}h^{\tilde\alpha},\\
			|R^{Q_2}_{s,t}|
			&\leq C_T\varepsilon^{1-4\tilde\alpha-6\kappa}
			(1+\norm{X}_{\alpha;[0,T]})^2
			e^{-\lambda_0ks}h^{2\tilde\alpha}.
		\end{align*}
		Combining the above estimates with \eqref{eqq005}, we have
		\begin{align*}
			\norm{Q}_\infty+\norm{Q'}_\infty
			\leq C\varepsilon^{1-6\kappa},~~
			\norm{Q}_{\tilde\alpha}+\norm{Q'}_{\tilde\alpha}
			\leq C_T\varepsilon^{1-2\tilde\alpha-7\kappa}.
		\end{align*}
		
		For $q\in\{Q_1,Q_2\}$, it follows from the sewing lemma that
		\begin{align*}
			\left|\int_s^tq_r\,\dd\X_r-q_sX_{s,t}-q'_s\XX_{s,t}\right|
			\leq C\Bigl(
			\norm{X}_{\alpha;[0,T]}\norm{R^q}_{2\tilde\alpha;[s,t]}
			h^{2\tilde\alpha+\alpha}
			+\norm{X}_{\alpha;[0,T]}^2
			\norm{q'}_{\tilde\alpha;[s,t]}h^{\tilde\alpha+2\alpha}
			\Bigr).
		\end{align*}
		
		Substituting the bounds for $Q_1$ and using \eqref{eqq005} yields
		\begin{align*}
			\left|\int_s^tQ_{1,r}\,\dd\X_r-Q_{1,s}X_{s,t}\right|
			\leq C\varepsilon^{1-7\kappa}h^{2\tilde\alpha},~~
			\left|\int_s^tQ_{1,r}\,\dd\X_r\right|
			\leq C\varepsilon^{1-7\kappa}h^{\tilde\alpha}.
		\end{align*}
		
		For $Q_2$, the sewing lemma implies
		\begin{align*}
			\left|\int_s^tQ_{2,r}\,\dd\X_r-Q_{2,s}X_{s,t}\right|
			\leq C_T\varepsilon^{1-7\kappa}e^{-\lambda_0ks}
			\left(h^{2\alpha}
			+\varepsilon^{-4\tilde\alpha}h^{2\tilde\alpha+\alpha}
			+\varepsilon^{-2\tilde\alpha}h^{\tilde\alpha+2\alpha}\right).
		\end{align*}
		If $h\leq\varepsilon^2$,  then
		\begin{align*}
			\left|\int_s^tQ_{2,r}\,\dd\X_r-Q_{2,s}X_{s,t}\right|
			\leq C_T\varepsilon^{1+2\alpha-4\tilde\alpha-7\kappa}
			e^{-\lambda_0ks}h^{2\tilde\alpha},~~
			\left|\int_s^tQ_{2,r}\,\dd\X_r\right|
			\leq C_T\varepsilon^{1-7\kappa}
			e^{-\lambda_0ks}h^\alpha.
		\end{align*}
		If $h\geq\varepsilon^2$, set $m:=\lceil h/\varepsilon^2\rceil$ and $t_j:=(s+j\varepsilon^2)\wedge t$, $0\leq j\leq m$. Then,
		\begin{align*}
			\left|\int_s^tQ_{2,r}\,\dd\X_r\right|
			\leq\sum_{j=0}^{m-1}
			\left|\int_{t_j}^{t_{j+1}}Q_{2,r}\,\dd\X_r\right|
			\leq C\varepsilon^{1+2\alpha-7\kappa}e^{-\lambda_0ks}.
		\end{align*}
		Because $h\geq\varepsilon^2$ and $\alpha<2\tilde\alpha$, we also get
		\begin{align*}
			\left|\int_s^tQ_{2,r}\,\dd\X_r-Q_{2,s}X_{s,t}\right|
			&\leq C_T\varepsilon^{1-7\kappa}e^{-\lambda_0ks}
			\bigl(\varepsilon^{2\alpha}+h^\alpha\bigr)\\
			&\leq C_T\varepsilon^{1+2\alpha-4\tilde\alpha-7\kappa}
			e^{-\lambda_0ks}h^{2\tilde\alpha},
		\end{align*}
		Therefore, using $(h\wedge\varepsilon^2)^\alpha
		\leq\varepsilon^{2\alpha-2\tilde\alpha}h^{\tilde\alpha}$, we obtain
		\begin{align*}
			\left\|\int_0^\cdot Q_{2,r}\,\dd\X_r\right\|_\infty
			&\leq C\varepsilon^{1+2\alpha-7\kappa},~~
			\sup_{0\leq s<t\leq \tau }\frac{\left|\int_s^tQ_{2,r}\,\dd\X_r\right|}
			{h^{\tilde\alpha}}
			\leq C\varepsilon^{1+2\alpha-2\tilde\alpha-7\kappa},\\
			\sup_{0\leq s<t\leq \tau }\frac{\left|\int_s^tQ_{2,r}\,\dd\X_r
				-Q_{2,s}X_{s,t}\right|}{h^{2\tilde\alpha}}
			&\leq C\varepsilon^{1+2\alpha-4\tilde\alpha-7\kappa}.
		\end{align*}
		Recall $V_{t}=\int_0^t(Q_{1,r}+Q_{2,r})\,\dd\X_r$ and $V'_{t}=Q_{t}$. Consequently, combining the bounds of $Q_{1}$ and $Q_{2}$, we  prove all bounds for $V$.
	\end{proof}
	
	\begin{lemma}\label{lemc3}
		Let $\tilde z$ be the solution from Lemma~\ref{lemc1}, with $\tilde z_0=\tilde a_0$. Set $\Gamma:=\tilde a-\tilde z$ and $\Gamma':=\tilde a'-\tilde z'$. On $\Omega_\varepsilon^{a,z}$,
		\begin{align*}
			&\norm{\Gamma}_{\infty;[0,\tau]}+\norm{\Gamma'}_{\infty;[0,\tau]}
			\leq C_T\varepsilon^{2\alpha-12\kappa},~~	\norm{\Gamma'}_{\tilde\alpha;[0,\tau]}
			\leq C\varepsilon^{1-2\tilde\alpha-7\kappa},\\
			&\norm{\Gamma}_{\tilde\alpha;[0,\tau]}
			+\norm{R^\Gamma}_{\tilde\alpha;[0,\tau]}
			\leq C\varepsilon^{2\alpha-13\kappa},~~
			\norm{R^\Gamma}_{2\tilde\alpha;[0,\tau]}
			\leq C\varepsilon^{1-2\tilde\alpha}.
		\end{align*}
		Moreover,
		$
		\norm{\tilde a}_{\infty;[0,\tau]}
		\leq C\varepsilon^{-2\kappa/3},~~
		\big\|(\tilde a,\tilde a')\big\|^{(\alpha,\tilde\alpha)}_{X;[0,\tau]}
		\leq C\varepsilon^{-2\kappa}.
		$
	\end{lemma}
	
	\begin{proof}
		On $\Omega_\varepsilon^{a,z}$, $\sup_{t\leq T}e^{|bX_t|}\leq\varepsilon^{-\kappa/3}$. Define
		\begin{align*}
			\rho_t&:=\int_0^t e^{-bX_r}M_r\,\dd r
			+\int_0^t e^{-bX_r}Q_r\,\dd\X_r,
			\qquad \rho'_t=e^{-bX_t}Q_t.
		\end{align*}
		For $0\leq s<t\leq\tau$, write $h=t-s$ and $k:=\varepsilon^{-2}$. In view of the estimates in Lemma \ref{lemc2}, we   bound the  drift part as
		\begin{align*}
			|\int_s^t e^{-bX_r}M_r\,\dd r|
			&\leq C(\varepsilon^{2-2q-20\kappa/3}
			+\varepsilon^{2\alpha-31\kappa/3})h^q,
			\quad q\in\{0,\tilde\alpha,2\tilde\alpha\}.
		\end{align*}
		For the rough part, set $\widehat Q_{j,t}:=e^{-bX_t}Q_{j,t}$, $j=1,2$.  By the sewing  lemma, we get
		\begin{align}
			&|\int_s^t\widehat Q_{j,r}\,\dd\X_r
			-\widehat Q_{j,s}X_{s,t}-\widehat Q'_{j,s}\XX_{s,t}|\notag\\
			\leq &C\Bigl(
			\norm{X}_{\alpha;[0,T]}
			\|R^{\widehat Q_j}\|_{2\tilde\alpha;[s,t]}
			h^{2\tilde\alpha+\alpha}
			+\norm{X}_{\alpha;[0,T]}^2
			\|\widehat Q'_j\|_{\tilde\alpha;[s,t]}
			h^{\tilde\alpha+2\alpha}\Bigr).\label{eq0120}
		\end{align}
		Thus, we are going to estimate  $R^{\widehat Q_j}$ and $\widehat Q'_j$ for our requirements.
		
		We note
		$
		R^{e^{-bX}}_{s,t}
		:=e^{-bX_t}-e^{-bX_s}+be^{-bX_s}X_{s,t}=b^2X_{s,t}^2\int_0^1(1-\theta)
		e^{-b(X_s+\theta X_{s,t})}\dd\theta.
		$
		It follows from the mean value formula that
		\begin{align*}
			|e^{-bX_t}-e^{-bX_s}|
			\leq C\varepsilon^{-\kappa/3}
			\norm{X}_{\alpha;[0,T]}h^\alpha,~~
			|R^{e^{-bX}}_{s,t}|
			\leq C\varepsilon^{-\kappa/3}
			\norm{X}_{\alpha;[0,T]}^2h^{2\alpha}.
		\end{align*}
		
		Using $
		\widehat Q'_{j,t}
		=e^{-bX_t}(Q'_{j,t}-bQ_{j,t}) $, we have
		\begin{align*} R^{\widehat Q_j}_{s,t}=e^{-bX_s}R^{Q_j}_{s,t}
			+Q_{j,s}R^{e^{-bX}}_{s,t}+(e^{-bX_t}-e^{-bX_s})(Q_{j,t}-Q_{j,s}).
		\end{align*}
		Using the bounds for $Q_1$ and $Q_2$ in Lemma \ref{lemc101}, we obtain
		\begin{align*}
			|R^{\widehat Q_1}_{s,t}|
			\leq C\varepsilon^{1-19\kappa/3}
			(1+\norm{X}_{\alpha;[0,T]})^2h^{2\tilde\alpha},~~
			|R^{\widehat Q_2}_{s,t}|
			\leq C\varepsilon^{1-4\tilde\alpha-19\kappa/3}
			(1+\norm{X}_{\alpha;[0,T]})^3
			e^{-\lambda_0ks}h^{2\tilde\alpha}.
		\end{align*}
		
		We note
		$
		\widehat Q'_{j,t}-\widehat Q'_{j,s}
		=e^{-bX_t}(Q'_{j,t}-Q'_{j,s}-b(Q_{j,t}-Q_{j,s}))+(e^{-bX_t}-e^{-bX_s})(Q'_{j,s}-bQ_{j,s}).
		$
		Then, Lemma \ref{lemc101} implies
		\begin{align*}
			|\widehat Q_{1,t}|+|\widehat Q'_{1,t}|
			&\leq C\varepsilon^{1-19\kappa/3},~~
			|\widehat Q'_{1,t}-\widehat Q'_{1,s}|
			\leq C\varepsilon^{1-19\kappa/3}
			(1+\norm{X}_{\alpha;[0,T]})^2h^{\tilde\alpha},\\
			|\widehat Q_{2,t}|+|\widehat Q'_{2,t}|
			&\leq C\varepsilon^{1-19\kappa/3}e^{-\lambda_0kt},~~
			|\widehat Q'_{2,t}-\widehat Q'_{2,s}|
			\leq C\varepsilon^{1-2\tilde\alpha-19\kappa/3}
			(1+\norm{X}_{\alpha;[0,T]})^2
			e^{-\lambda_0ks}h^{\tilde\alpha}.
		\end{align*}
		
		Because of \eqref{eq0120} and the bounds for $\widehat{Q}_{1}$, we have
		\begin{align*}
			|\int_s^t\widehat Q_{1,r}\dd\X_r
			-\widehat Q_{1,s}X_{s,t}|
			\leq C\varepsilon^{1-22\kappa/3}h^{2\tilde\alpha},
			~~|\int_s^t\widehat Q_{1,r}\dd\X_r|
			\leq C\varepsilon^{1-22\kappa/3}h^{\tilde\alpha}.
		\end{align*}
		
		For $\widehat Q_2$, we also have
		\begin{align*}
			|\int_s^t\widehat Q_{2,r}\dd\X_r
			-\widehat Q_{2,s}X_{s,t}|\leq C\varepsilon^{1-22\kappa/3}e^{-\lambda_0ks}
			\left(h^{2\alpha}
			+\varepsilon^{-4\tilde\alpha}h^{2\tilde\alpha+\alpha}
			+\varepsilon^{-2\tilde\alpha}h^{\tilde\alpha+2\alpha}\right).
		\end{align*}
		If $h\leq\varepsilon^2$,  it holds
		\begin{align*}
			|\int_s^t\widehat Q_{2,r}\dd\X_r
			-\widehat Q_{2,s}X_{s,t}|
			&\leq C\varepsilon^{1+2\alpha-4\tilde\alpha-22\kappa/3}
			e^{-\lambda_0ks}h^{2\tilde\alpha},\\
			|\int_s^t\widehat Q_{2,r}\dd\X_r|
			&\leq C\varepsilon^{1-22\kappa/3}
			e^{-\lambda_0ks}h^\alpha.
		\end{align*}
		For $h\geq\varepsilon^2$, by the partition $t_i=(s+i\varepsilon^2)\wedge t$, $0\leq i\leq m$ with $m=\lceil h/\varepsilon^2\rceil$, we can obtain
		\begin{align*}
			|\int_s^t\widehat Q_{2,r}\dd\X_r|
			\leq C\varepsilon^{1+2\alpha-22\kappa/3}
			e^{-\lambda_0ks}\sum_{i=0}^{m-1}e^{-\lambda_0i}
			\leq C\varepsilon^{1+2\alpha-22\kappa/3}
			e^{-\lambda_0ks}.
		\end{align*}
		Thus,
		$
		\left|\int_s^t\widehat Q_{2,r}\,\dd\X_r
		-\widehat Q_{2,s}X_{s,t}\right|
		\leq C\varepsilon^{1+2\alpha-4\tilde\alpha-22\kappa/3}
		e^{-\lambda_0ks}h^{2\tilde\alpha}.
		$
		
		Collecting the two cases, we get for all $s<t$,
		\begin{align*}
			\left|\int_s^t\widehat Q_{2,r}\,\dd\X_r\right|
			\leq C\varepsilon^{1-22\kappa/3}e^{-\lambda_0ks}
			(h\wedge\varepsilon^2)^\alpha
			\leq C\varepsilon^{1+2\alpha-2\tilde\alpha-22\kappa/3}
			h^{\tilde\alpha}.
		\end{align*}
		Furthermore, we derive
		\begin{align*}
			\left\|\int_0^\cdot e^{-bX_r}Q_r\,\dd\X_r\right\|_\infty
			+\left\|\int_0^\cdot e^{-bX_r}Q_r\,\dd\X_r\right\|_{\tilde\alpha}
			&\leq C\varepsilon^{1-22\kappa/3},\\
			\left|\int_s^t e^{-bX_r}Q_r\,\dd\X_r
			-e^{-bX_s}Q_sX_{s,t}\right|
			&\leq C\varepsilon^{1+2\alpha-4\tilde\alpha-22\kappa/3}
			h^{2\tilde\alpha}.
		\end{align*}
		
		Combining the bounds for the drift and diffusion terms, we get
		\begin{align*}
			\norm{\rho}_\infty+\norm{\rho}_{\tilde\alpha}
			\leq C\varepsilon^{2\alpha-31\kappa/3},~~
			\norm{R^\rho}_{2\tilde\alpha}
			\leq C\varepsilon^{1+2\alpha-4\tilde\alpha-22\kappa/3},
		\end{align*}
		where all seminorms are on $[0,\tau]$.
		
		Set $\hat{a}_{t}:=e^{-bX_{t}}\tilde{a}_{t}$. By Lemma 2.11 in \cite{CaoGao2024}, we have
		\begin{align*}
			\hat{a}_{t}
			&=\hat a_0+\int_0^t  ( q_1\hat a_r+q_2e^{2bX_r}\hat a_r^3)\dd r+\int_0^t e^{-bX_r}M_r\dd r
			+\int_0^t e^{-bX_r}Q_r\dd\mathbf X_r\\
			&=\hat a_0+\int_0^t  ( q_1\hat a_r+q_2e^{2bX_r}\hat a_r^3)\dd r
			+\rho_t.
		\end{align*}
		
		Set  $\hat\Gamma_t:=e^{-bX_t}\Gamma_t$ and $f_t:=\hat \Gamma_t-\rho_t$. $f_{t}$ satisfies
		\begin{align*}
			f_t
			=\int_0^tq_1(f_r+\rho_r)\dd r+\int_0^tq_2e^{2bX_r}
			\left[(f_r+\hat z_r+\rho_r)^3-\hat z_r^3\right]\,\dd r,
			~~f_0=0.
		\end{align*}
		For $x,y,z\in\mathbb R$, we note
		\begin{align}\label{eq1021}
			-x\left[(x+y+z)^3-y^3\right]
			\leq-C_{1}x^4+C_{2}(z^4+y^2z^2).
		\end{align}
		Using $q_2\leq0$ and \eqref{eq1021}, we obtain
		\begin{align*}
			|f_t|^2
			=&2q_1\int_0^tf_r(f_r+\rho_r)\dd r+2q_2\int_0^te^{2bX_r}f_r
			[(f_r+\hat z_r+\rho_r)^3-\hat z_r^3]\dd r\\
			\leq&C\int_0^t|f_r|^2\dd r
			+C\int_0^t|\rho_r|^2\dd r+C\varepsilon^{-2\kappa/3}\int_0^t
			(|\rho_r|^4+|\hat z_r|^2|\rho_r|^2)\dd r\\
			\leq&C\int_0^t|f_r|^2\,\dd r
			+C\varepsilon^{4\alpha-22\kappa},
		\end{align*}
		where we use $\norm{\hat z}_\infty\leq C\varepsilon^{-\kappa/3}$ and $\norm{\rho}_\infty\leq C_T\varepsilon^{2\alpha-31\kappa/3}$. Gronwall's inequality  yields
		\begin{align*}
			\norm{f}_\infty+\norm{\hat \Gamma}_\infty
			\leq C\varepsilon^{2\alpha-11\kappa},~~
			\norm{ \Gamma}_\infty
			\leq\varepsilon^{-\kappa/3}\norm{\hat  \Gamma}_\infty
			\leq C\varepsilon^{2\alpha-12\kappa}.
		\end{align*}
		In view of Lemma \ref{lemc1}, we further get
		$
		\norm{\tilde a}_\infty
		\leq\norm{\tilde z}_\infty+\norm{\Gamma}_\infty
		\leq C\varepsilon^{-2\kappa/3}.
		$
		
		We next estimate the H\"{o}lder seminorm.  We write
		\begin{align*}
			f_t-f_s=
			\int_s^t
			[q_1+q_2\left(\tilde a_r^2
			+\tilde a_r\tilde z_r+\tilde z_r^2\right)]
			\hat\Gamma_r\dd r.
		\end{align*}
		Then, we can deduce
		\begin{align*}
			|f_t-f_s|
			\leq C \varepsilon^{2\alpha-37\kappa/3}|t-s|,~~
			|\hat \Gamma_t-\hat \Gamma_s|
			\leq|f_t-f_s|+|\rho_t-\rho_s|
			\leq C\varepsilon^{2\alpha-37\kappa/3}|t-s|^{\tilde\alpha}.
		\end{align*}
		The mean value formula implies
		\begin{align*}
			|\Gamma_t-\Gamma_s|
			\leq\varepsilon^{-\kappa/3}|\hat \Gamma_t-\hat \Gamma_s|
			+C\varepsilon^{-\kappa/3}\norm{X}_{\alpha;[0,T]}
			|\hat \Gamma_s|h^\alpha
			\leq C\varepsilon^{2\alpha-13\kappa}h^{\tilde\alpha}.
		\end{align*}
		Because $\Gamma'=b\Gamma+Q$, the bounds for $Q$ in Lemma \ref{lemc101} imply
		\begin{align*}
			\norm{\Gamma'}_\infty&\leq C\varepsilon^{2\alpha-12\kappa},~~
			\norm{\Gamma'}_{\tilde\alpha}
			\leq C(\varepsilon^{2\alpha-13\kappa}
			+\varepsilon^{1-2\tilde\alpha-7\kappa})
			\leq C\varepsilon^{1-2\tilde\alpha-7\kappa},\\
			|R^\Gamma_{s,t}|&\leq|\Gamma_t-\Gamma_s|+|\Gamma'_s||X_{s,t}|
			\leq C\varepsilon^{2\alpha-13\kappa}h^{\tilde\alpha}.
		\end{align*}
		For the $2\tilde\alpha$-H\"{o}lder norm of the remainder $R^{\Gamma}$, using $\hat \Gamma=f+\rho$ and $\rho'_{s}=e^{-bX_s}Q_s$, we derive
		\begin{align*}
			\hat \Gamma_t-\hat \Gamma_s-\rho'_{s}X_{s,t}
			=f_t-f_s+R^\rho_{s,t},
			~~\Gamma'_s=b\Gamma_s+Q_s=e^{bX_s}(b\hat \Gamma_s+\rho'_s).
		\end{align*}
		From  these identities, we have
		\begin{align*}
			R^\Gamma_{s,t}
			=e^{bX_s}(f_t-f_s+R^\rho_{s,t})+\hat \Gamma_s(e^{bX_t}-e^{bX_s}-be^{bX_s}X_{s,t})+(e^{bX_t}-e^{bX_s})(\hat \Gamma_t-\hat \Gamma_s).
		\end{align*}
		By the above bounds of $f$, $\rho$, $\Gamma$ and $\hat{\Gamma}$, we obtain
		$
		|R^\Gamma_{s,t}|
		\leq C\varepsilon^{1-2\tilde\alpha}h^{2\tilde\alpha}.
		$
		Consequently, the bounds for $\tilde a=\tilde z+\Gamma$ now follows from Lemma \ref{lemc1} and the triangle inequality.
	\end{proof}
	
	\subsection{Proof of Theorem~\ref{theo010}}
	
	\begin{lemma}\label{lemc4}
		For sufficiently small $\varepsilon$, $\tau=T$ on $\Omega_\varepsilon^{a,z}$.
	\end{lemma}
	
	\begin{proof}
		
		Since $a=\tilde a e_1$, $z=\tilde z e_1$ and $\norm{x e_1}_r=|x|$ for every $r\in\mathbb R$, these scalar estimates in Lemmas~\ref{lemc1} and \ref{lemc3}  also hold for the controlled pairs in $\mathcal N$. Thus, on $\Omega_\varepsilon^{a,z}\subset\Omega_\varepsilon^X$, we have
		\begin{align*}
			\norm{\tilde a}_{\infty;[0,\tau]}
			\leq C\varepsilon^{-2\kappa/3},~~
			\big\|(\tilde a,\tilde a')\big\|
			^{(\alpha,\tilde\alpha)}_{X;[0,\tau]}
			\leq C\varepsilon^{-2\kappa}.
		\end{align*}
		Lemma \ref{lems006} yields
		$
		\big\|(\psi,\psi')\big\|^{(\alpha,\tilde\alpha,\varepsilon)}
		_{X,\gamma;[0,\tau]}\leq C\varepsilon^{-\kappa/3}.
		$
		For sufficiently small $\varepsilon$, both norms are strictly below $\varepsilon^{-3\kappa}$. If $\tau<T$, continuity from Lemma \ref{ccrp} contradicts the definition of $\tau$. Therefore, $\tau=T$.
	\end{proof}
	
	\begin{proof}[Proof of Theorem~\ref{theo010}]
		Set $\Omega_0:=\Omega_\varepsilon^{a,z}$. By \eqref{eq0111}, we know
		$
		\mathbb P(\Omega_0)
		\geq1-C_{p}\varepsilon^{p\kappa/3}.
		$
		Lemma \ref{lemc4}  ensures $\tau =T$ on $\Omega_0$. Recall $E_t=\psi_t-S(\varepsilon^{-2}t)\psi_0$ and $E'_t=\psi'_t$, as in Lemma \ref{lems021}. In the original scale, we have
		\begin{align*}
			\mathcal R_t
			=\varepsilon\left(\Gamma_{\varepsilon^2t}e_1
			+E_{\varepsilon^2t}\right),~~
			\mathcal R'_t
			=\varepsilon^{1+2H}
			(\Gamma'_{\varepsilon^2t}e_1+E'_{\varepsilon^2t}),~~
			R^{\mathcal R}_{s,t}
			=\varepsilon\left(R^\Gamma_{\varepsilon^2s,\varepsilon^2t}e_1
			+R^E_{\varepsilon^2s,\varepsilon^2t}\right).
		\end{align*}
		The five norms transform as follows:
		\begin{align*}
			&\norm{\mathcal R}_{\infty,\gamma}
			\leq\varepsilon\left(\norm{\Gamma}_\infty
			+\norm{E}_{\infty,\gamma}\right),~~
			\norm{\mathcal R'}_{\infty,\gamma-\alpha}
			\leq\varepsilon^{1+2H}
			\left(\norm{\Gamma'}_\infty+\norm{E'}_{\infty,\gamma-\alpha}\right),\\
			&\norm{\mathcal R'}_{\tilde\alpha,\gamma-2\alpha}
			\leq\varepsilon^{1+2H+2\tilde\alpha}
			\left(\norm{\Gamma'}_{\tilde\alpha}
			+\norm{E'}_{\tilde\alpha,\gamma-2\alpha}\right),~~
			\norm{R^{\mathcal R}}_{\tilde\alpha,\gamma-\alpha}
			\leq\varepsilon^{1+2\tilde\alpha}
			\left(\norm{R^\Gamma}_{\tilde\alpha}
			+\norm{R^E}_{\tilde\alpha,\gamma-\alpha}\right),\\
			&\norm{R^{\mathcal R}}_{2\tilde\alpha,\gamma-2\alpha}
			\leq\varepsilon^{1+4\tilde\alpha}
			\left(\norm{R^\Gamma}_{2\tilde\alpha}
			+\norm{R^E}_{2\tilde\alpha,\gamma-2\alpha}\right),
		\end{align*}
		where the  norms on the left are taken over $[0,T\varepsilon^{-2}]$, while those on the right  are taken over $[0,T]$.
		Consequently, Lemmas \ref{lems021} and \ref{lemc3} yield
		$
		\big\|(\mathcal R,\mathcal R')\big\|^{(\alpha,\tilde\alpha)}
		_{B^H,\gamma;[0,T\varepsilon^{-2}]}
		\leq C_T\varepsilon^{1+2\alpha-12\kappa}.
		$
	\end{proof}

	\section{Applications}
	\label{sec:applications}
	
	In this section, we give three examples to illustrate Theorem~\ref{theo010}.
	
	\subsection{Nonlinear diffusion operator}
	\label{subsec:general-noise}
	Let $\{e_k\}_{k\geq1}$ be the orthonormal eigenbasis of $\A$ from
	Assumption~\ref{assu1}, with $e_1$ spanning its kernel, and write
	$u_k=\langle u,e_k\rangle$. Let $\mathcal{Q}$ be diagonal in this basis,
	$\mathcal{Q}e_k=d_ke_k$, and choose $\chi\in C_c^\infty(\mathbb R;[0,1])$
	with $\chi=1$ on $[-1,1]$. Set
	\begin{equation}\label{eq303}
		h(x)=x^2\chi(x),\qquad
		G(u)=\mathcal{Q}u+\eta_c h(u_2)e_1+\eta_s h(u_1)e_2,
		~~\eta_c\eta_s\ne0.
	\end{equation}
	Here $\eta_c,\eta_s$ are real parameters. The linear operator
	$\mathcal{Q}$ will be specified for each equation below.
	
	\begin{lemma}\label{lemQ}
		Suppose that, for every $r\in\mathbb R$,
		\begin{equation}\label{eq302}
			\|\mathcal{Q}v\|_{r-\sigma}\le C_r\|v\|_r,\qquad
			\|\mathcal{Q}^2v\|_{r-2\sigma}\le C_r\|v\|_r,
			\qquad 0\le\sigma<\alpha.
		\end{equation}
		Then the diffusion operator $G$ defined in~\eqref{eq303}
		satisfies Assumption~\ref{assu5}. Moreover,
		\[
		G(0)=0,\qquad DG(0)=\mathcal{Q},\qquad DG_c(0)=d_1\Pc,
		\qquad DG_s(0)e_1=0.
		\]
	\end{lemma}
	\begin{proof}
		For every $r\in\mathbb R$ and  $k\geq 1$, we have
		\begin{equation}\label{eq301}
			|v_k|\le (1+\lambda_k)^{-r}\|v\|_r,
			\qquad \|e_k\|_{r-\sigma}=(1+\lambda_k)^{r-\sigma}.
		\end{equation}
		Since $h\in C_c^\infty(\mathbb R)$, its first three derivatives
		are bounded. For $j=1,2,3$,
		\begin{align*}
			D^j(G-\mathcal{Q})(u)[v^{(1)},\ldots,v^{(j)}]
			={}&\eta_c h^{(j)}(u_2)\prod_{m=1}^j v^{(m)}_2\,e_1+\eta_s h^{(j)}(u_1)\prod_{m=1}^j v^{(m)}_1\,e_2.
		\end{align*}
		Consequently,~\eqref{eq301} implies
		$
		\sup_{u\in\cH^r}
		\|D^j(G-\mathcal{Q})(u)\|_{\mathcal L^j(\cH^r;\cH^{r-\sigma})}
		\le C_{r,j}\|h^{(j)}\|_\infty<\infty.
		$
		Together with~\eqref{eq302}, this verifies the
		required bounds for $D^jG$ on the three scales
		$r\in\{\gamma,\gamma-\alpha,\gamma-2\alpha\}$.
		As $h(0)=h'(0)=0$, $G(0)=0$ and $DG(0)=\mathcal{Q}$.
		
		For the remaining composition condition, take $x=u_1$ and $y=u_2$.
		A direct calculation yields
		\begin{align}\label{eq305}
			DG(u)G(u)&=\mathcal{Q}^2u+f_1(x,y)e_1+f_2(x,y)e_2,\\
			f_1(x,y)&=\eta_c\bigl[d_1h(y)+d_2yh'(y)\bigr]
			+\eta_c\eta_s h'(y)h(x),\notag\\
			f_2(x,y)&=\eta_s\bigl[d_2h(x)+d_1xh'(x)\bigr]
			+\eta_c\eta_s h'(x)h(y).\notag
		\end{align}
		The first partial derivatives of $f_1,f_2$ are uniformly bounded,
		since $h,h',h''$ and $x h''(x)$ are bounded. By
		\eqref{eq301}, their contribution has bounded derivative
		from $\cH^{\gamma-\alpha}$ to $\cH^{\gamma-2\alpha-\sigma}$.
		For the linear part,~\eqref{eq302} yields
		$
		\|\mathcal{Q}^2v\|_{\gamma-2\alpha-\sigma}
		\le C\|v\|_{\gamma-2\alpha+\sigma}
		\le C\|v\|_{\gamma-\alpha},
		$
		because $\sigma<\alpha$. Therefore, the right-hand side of~\eqref{eq305}
		extends to a continuously differentiable map from
		$\cH^{\gamma-\alpha}$ to $\cH^{\gamma-2\alpha-\sigma}$,
		with uniformly bounded derivative, as required. The last assertions follow
		from diagonality of $\mathcal{Q}$.
	\end{proof}
	
	The nonlinear terms in~\eqref{eq303} genuinely couple the critical
	and stable modes. 
	More explicitly, writing $v=ae_1+\psi$ with $\psi\in\Ps\cH^\gamma$,
	we have, whenever $\varepsilon|a|\le1$ and
	$\varepsilon|\psi_2|\le1$,
	\begin{align*}
		\varepsilon^{-1}\Pc G(\varepsilon v)
		&=d_1 ae_1+\varepsilon\eta_c\psi_2^2e_1,\\
		\varepsilon^{-1}\Ps G(\varepsilon v)
		&=\mathcal Q\psi+\varepsilon\eta_s a^2e_2.
	\end{align*}
	These identities show that the nonlinear diffusion couples the critical and stable modes in both directions. Although these coupling terms do not appear in the leading-order amplitude equation, their contributions to the rough integrals must be controlled to justify the approximation.

	In the examples below, $\mathbf B^H=(B^H,\mathbb B^H)$ denotes the
	canonical geometric rough path associated with a real fractional
	Brownian motion of Hurst index $H\in(1/3,1/2)$, with
	$\mathbb B^H_{s,t}=\frac12(B^H_t-B^H_s)^2$.
	As in Section~3, $\X=(X,\XX)$ denotes its rescaling to the slow
	time scale, so that $X_t=\varepsilon^{2H}B^H_{\varepsilon^{-2}t}$
	and $\XX_{s,t}=\frac12(X_t-X_s)^2$.

	\subsection{Stochastic Allen-Cahn equation}
	\label{subsec:ac}
	On the spatial interval $[0,\pi]$, consider the stochastic
	Allen--Cahn equation with homogeneous Dirichlet boundary conditions:
	\begin{equation}\label{eq:app-AC}
		\begin{cases}
			\dd u_t=\bigl[(\partial_x^2+I)u_t+\varepsilon^2\nu u_t-u_t^3\bigr]\dd t
			+\varepsilon^{2H}G(u_t)\dd\mathbf B_t^H,\\
			u_t(0)=u_t(\pi)=0.
		\end{cases}
	\end{equation}
	Set $\cH=L^2(0,\pi)$, $\A=\partial_x^2+I$,
	$\Lop=\nu I$, and $\F(u,v,w)=-uvw$, where $\nu\in\mathbb R$.
	In~\eqref{eq303}, choose $\mathcal{Q}=(I-\partial_x^2)^\sigma$.
	The normalized Dirichlet eigenfunctions satisfy
	\[
	e_k(x)=\sqrt{\frac2\pi}\sin(kx),\qquad
	\A e_k=-(k^2-1)e_k,\qquad k\ge1.
	\]
	Thus $\ker\A=\operatorname{span}\{e_1\}$,
	$\lambda_2=3$, and $\lambda_k\asymp k^2$. Take
	$\gamma=1/2$ and $\mu=2\alpha$. Since
	$\cH^{1/2}=H_0^1(0,\pi)$ with equivalent norms and
	$H_0^1(0,\pi)$ is an algebra,
	\[
	\|\F(u,v,w)\|_{\gamma-\mu}
	\le\|uvw\|_\gamma
	\le C\|u\|_\gamma\|v\|_\gamma\|w\|_\gamma,
	\qquad
	\langle\F_c(e_1,e_1,e_1),e_1\rangle=-\frac3{2\pi}<0.
	\]
	The perturbation $\Lop:\cH^\gamma\to\cH^{\gamma-\mu}$ is
	bounded and commutes with $\Pc,\Ps$. On the spectral basis,
	$\mathcal{Q}e_k=d_ke_k$ with $d_k=(1+k^2)^\sigma$, and
	\begin{equation}\label{eq:app-AC-noise}
		\|\mathcal{Q}v\|_{r-\sigma}^2
		=\sum_{k\ge1}k^{4(r-\sigma)}(1+k^2)^{2\sigma}|v_k|^2
		\le 2^{2\sigma}\|v\|_r^2,\qquad r\in\mathbb R.
	\end{equation}
	The same calculation with $2\sigma$ gives the second bound in
	\eqref{eq302}. Lemma~\ref{lemQ} therefore
	verifies Assumption~\ref{assu5}, with
	\begin{align*}
		DG(0)=(I-\partial_x^2)^\sigma,~~
		DG_c(0)=2^\sigma\Pc,~~DG_s(0)e_1=0.
	\end{align*}
	All assumptions of Theorem~\ref{theo010} are thus satisfied.
	For $u_0^\varepsilon=\varepsilon(a_0e_1+r_0)$, where $a_0\in\mathbb R$
	and $r_0\in\Ps\cH^{1/2}$ are fixed, introduce the amplitude equation as 
	\begin{align*}
		\dd z_t=\left(\nu z_t-\frac3{2\pi}z_t^3\right)\dd t
		+2^\sigma z_t\dd\X_t,\quad z_0=a_0.
	\end{align*}
	Set 
	$
	u_t^{\mathrm{app}}=\varepsilon z_{\varepsilon^2t}e_1
	+\varepsilon S(t)r_0,
	$
	$\mathcal R=u-u^{\mathrm{app}}$ and
	$\mathcal R'_t=\varepsilon^{2H}G(u_t)-
	\varepsilon^{1+2H}2^\sigma z_{\varepsilon^2t}e_1$,
	Theorem \ref{theo010} yields, on its high-probability events,
	\begin{equation*}
		\big\|(\mathcal R,\mathcal R')\big\|^{(\alpha,\tilde\alpha)}
		_{B^H,1/2;[0,T\varepsilon^{-2}]}
		\le C_T\varepsilon^{1+2\alpha-12\kappa}.
	\end{equation*}
	
	\subsection{Stochastic Swift-Hohenberg equation}
	\label{subsec:sh}
	On the spatial interval $[0,\pi]$, consider the stochastic
	Swift-Hohenberg equation with homogeneous Neumann-type
	boundary conditions:
	\begin{equation}\label{eq:app-SH}
		\begin{cases}
			\dd u_t
			=\bigl[-(I+\partial_x^2)^2u_t
			+\varepsilon^2\nu u_t-u_t^3\bigr]\dd t
			+\varepsilon^{2H}G(u_t)\dd\mathbf B_t^H,\\
			\partial_xu_t(0)=\partial_xu_t(\pi)=0,\\
			\partial_x^3u_t(0)=\partial_x^3u_t(\pi)=0.
		\end{cases}
	\end{equation}
	Set $\cH=L^2(0,\pi)$, $\A=-(I+\partial_x^2)^2$,
	$\Lop=\nu I$, $\F(u,v,w)=-uvw$ and
	$\mathcal{Q}=(I-\A)^\sigma$ in~\eqref{eq303}.
	The normalized Neumann eigenfunctions satisfy  $\A e_j=-\lambda_j e_j$, where
	\begin{align*}
		e_1(x)&=\sqrt{\frac2\pi}\cos x,~~
		\lambda_1=0,~~
		e_2(x)=\frac1{\sqrt\pi},~~
		\lambda_2=1,\\
		e_j(x)&=\sqrt{\frac2\pi}\cos((j-1)x),~~
		\lambda_j=((j-1)^2-1)^2,\quad j\ge3.
	\end{align*}
	Thus $\ker\A=\operatorname{span}\{e_1\}$ and
	$\lambda_j\asymp j^4$.
	Moreover, $\cH^{1/4}=H^1(0,\pi)$
	with equivalent norms. Hence, taking $\gamma=1/4$ and $\mu=2\alpha$,
	\[
	\|\F(u,v,w)\|_{\gamma-\mu}
	\le\|uvw\|_\gamma
	\le C\|u\|_\gamma\|v\|_\gamma\|w\|_\gamma,
	\qquad
	\langle\F_c(e_1,e_1,e_1),e_1\rangle=-\frac3{2\pi}<0.
	\]
	Also, $\Lop=\nu I$ satisfies Assumption~\ref{assu2}.
	For the diffusion, we obtain $d_j=(1+\lambda_j)^\sigma$,
	$
	\|\mathcal{Q}v\|_{r-\sigma}=\|v\|_r$, $
	\|\mathcal{Q}^2v\|_{r-2\sigma}=\|v\|_r.
	$
	It follows from  Lemma \ref{lemQ} that 
	\begin{align*}
		DG(0)=(I-\A)^\sigma,~~
		DG_c(0)=\Pc,~~ DG_s(0)e_1=0.
	\end{align*}
	
	For $u_0^\varepsilon=\varepsilon(a_0e_1+r_0)$, where $a_0\in\mathbb R$
	and $r_0\in\Ps\cH^{1/4}$ are fixed, introduce the amplitude equation as 
	\begin{align*}
		\dd z_t=\left(\nu z_t-\frac3{2\pi}z_t^3\right)\dd t
		+z_t\dd\X_t,\quad z_0=a_0.
	\end{align*}
	Define $u_t^{\mathrm{app}}=\varepsilon z_{\varepsilon^2t}e_1
	+\varepsilon S(t)r_0$.  Thus, Theorem \ref{theo010}  shows
	\begin{equation*}
		\big\|(\mathcal R,\mathcal R')\big\|^{(\alpha,\tilde\alpha)}
		_{B^H,1/4;[0,T\varepsilon^{-2}]}
		\le C_T\varepsilon^{1+2\alpha-12\kappa},
	\end{equation*}
	where $\mathcal R=u-u^{\mathrm{app}}$ and
	$\mathcal R'_t=\varepsilon^{2H}G(u_t)
	-\varepsilon^{1+2H}z_{\varepsilon^2t}e_1$.

	\subsection{Stochastic Cahn-Hilliard equation}
	\label{subsec:ch}
	On the spatial interval $[0,\pi]$, consider the stochastic
	Cahn-Hilliard equation with homogeneous Neumann-type
	boundary conditions:
	\begin{equation}\label{eq:app-CH}
		\begin{cases}
			\dd u_t
			=-\partial_x^2\bigl[\partial_x^2u_t
			+(1+\varepsilon^2\nu)u_t-u_t^3\bigr]\dd t
			+\varepsilon^{2H}G(u_t)\dd\mathbf B_t^H,\\
			\partial_xu_t(0)=\partial_xu_t(\pi)=0,\\
			\partial_x^3u_t(0)=\partial_x^3u_t(\pi)=0.
		\end{cases}
	\end{equation}
	Let $\cH=L_0^2(0,\pi)$ be the subspace of
	$L^2(0,\pi)$ consisting of functions with zero spatial mean.
	Set $\A=-\partial_x^4-\partial_x^2$,
	$\Lop=-\nu\partial_x^2$,
	$\F(u,v,w)=\partial_x^2(uvw)$,
	and $\mathcal Q=(I-\A)^\sigma$.
	The mean-zero Neumann eigenfunctions  satisfy 
	\begin{align*}
		\A e_k=-k^2(k^2-1)e_k, ~~e_k(x)=\sqrt{\frac2\pi}\cos(kx), ~~k\geq 1.
	\end{align*}
	Thus $\ker\A=\operatorname{span}\{e_1\}$,
	$\lambda_2=12$ and $\lambda_k\asymp k^4$.
	Choose $\gamma=1/2$ and $\mu=2\alpha$. The spectral norm gives
	\[
	\cH^{1/2}
	=\bigl\{u\in H^2(0,\pi):\ 
	\textstyle\int_0^\pi u(x)\,\dd x=0,\ 
	u_x(0)=u_x(\pi)=0\bigr\}
	\]
	with equivalent norms. Since $H^2(0,\pi)$ is an algebra, $uvw\in H^2(0,\pi)$.
	The Neumann boundary conditions on $u,v,w$ imply that
	$(uvw)'(0)=(uvw)'(\pi)=0$, so
	$\partial_x^2(uvw)\in L_0^2(0,\pi)$. Since $\gamma-\mu<0$,
	\begin{equation*}
		\|\F(u,v,w)\|_{\gamma-\mu}
		\le\|\partial_x^2(uvw)\|_{L^2}
		\le C\|u\|_\gamma\|v\|_\gamma\|w\|_\gamma.
	\end{equation*}
	The operator $\Lop:\cH^\gamma\to\cH^{\gamma-\mu}$ is bounded because
	$k^2\lesssim(1+\lambda_k)^\mu$ if $\mu>1/2$, and commutes
	with $\Pc,\Ps$. Integration by parts yields
	\begin{align*}
		\langle\F_c(e_1,e_1,e_1),e_1\rangle
		=\int_0^\pi\partial_x^2(e_1^3)e_1\,\dd x
		=-\int_0^\pi e_1^4\,\dd x
		=-\frac3{2\pi}<0.
	\end{align*}
	For the diffusion, $d_k=(1+\lambda_k)^\sigma$, 
	$
	\|\mathcal{Q}v\|_{r-\sigma}=\|v\|_r$ and
	$\|\mathcal{Q}^2v\|_{r-2\sigma}=\|v\|_r.
	$
	Thus, Lemma \ref{lemQ}  implies
	\begin{align*}
		DG(0)=(I-\A)^\sigma,~~
		DG_c(0)=\Pc,~~ DG_s(0)e_1=0.
	\end{align*}
	Both the drift and the diffusion terms preserve the mean-zero space.
	For $u_0^\varepsilon=\varepsilon(a_0e_1+r_0)$ with
	$a_0\in\mathbb R$ and fixed $r_0\in\Ps\cH^{1/2}$,
	the amplitude equation is
	\begin{align*}
		\dd z_t=\left(\nu z_t-\frac3{2\pi}z_t^3\right)\dd t
		+z_t\dd\X_t,\quad z_0=a_0.
	\end{align*}
	Setting $u_t^{\mathrm{app}}=\varepsilon z_{\varepsilon^2t}e_1
	+\varepsilon S(t)r_0$, we obtain 
	from Theorem \ref{theo010},
	\begin{equation*}
		\big\|(\mathcal R,\mathcal R')\big\|^{(\alpha,\tilde\alpha)}
		_{B^H,1/2;[0,T\varepsilon^{-2}]}
		\le C_T\varepsilon^{1+2\alpha-12\kappa},
	\end{equation*}
	where $\mathcal R=u-u^{\mathrm{app}}$ and
	$\mathcal R'_t=\varepsilon^{2H}G(u_t)
	-\varepsilon^{1+2H}z_{\varepsilon^2t}e_1$.

	\subsection{Explicit solution of the amplitude equations}
	\label{subsec:explicit-amp}
	Each example has the scalar amplitude equation
	\begin{equation*}
		\dd z_t=(\nu z_t-cz_t^3)\dd t+bz_t\dd\X_t,
		\qquad z_0=a_0,\quad c=\frac3{2\pi},
	\end{equation*}
	where $b=2^\sigma$ for the Allen--Cahn equation and $b=1$ for
	the other two equations. Since $\X$ is geometric, the change
	of variables $y_t=e^{-bX_t}z_t$ gives
	\[
	\dot y_t=\nu y_t-ce^{2bX_t}y_t^3,\qquad y_0=a_0.
	\]
	Solving this scalar ordinary differential equation yields
	\begin{equation*}
		z_t=\frac{a_0\exp(\nu t+bX_t)}
		{\left(1+2ca_0^2\int_0^t
			\exp(2\nu r+2bX_r)\,\dd r\right)^{1/2}},
		\qquad 0\le t\le T.
	\end{equation*}

	\section*{Acknowledgements}
	This work is supported in part by the NSFC Grant Nos. 12571164, 
	12601443, the Jiangsu Provincial Scientific Research Center of Applied Mathematics under Grant No. BK20233002 and China Scholarship Council. D.J. Pr\"omel gratefully acknowledges his affiliation with the Department of Mathematics at King’s College London, United Kingdom.
	\section*{Data Availability Statements}
	Data sharing not applicable to this article as no datasets were generated or analyzed during the current study.
	\section*{Conflict of Interest}
	The authors declare that they have no conflict of interest.
	\section*{AI Disclosure Statement}
	The authors used AI to assist in drafting the manuscript, refining the language, and carefully checking the proofs of the main theorems. All mathematical results and conceptual ideas were independently developed by the authors. The authors have carefully reviewed and revised the manuscript and take full responsibility for all content.

\end{document}